\documentclass[11pt,letterpaper]{article}
\usepackage[T1]{fontenc}
\usepackage{lmodern,amsmath,amsthm,amssymb,mathtools,microtype}
\usepackage[textwidth=6.02in,textheight=8.90in,centering,headheight=14pt,headsep=18pt,footskip=28pt]{geometry}
\usepackage{fancyhdr}
\usepackage{xcolor}
\usepackage{tikz}
\usepackage[hidelinks]{hyperref}
\hypersetup{pdftitle={The Marcus--de Oliveira conjecture for one spectrum on a circle or a line},pdfauthor={Huajun Huang},pdfkeywords={determinantal conjecture, Marcus--de Oliveira conjecture, determinantal range, unitary orbit, commuting pencils}}
\numberwithin{equation}{section}
\newtheorem{theorem}{Theorem}[section]
\newtheorem{lemma}[theorem]{Lemma}
\newtheorem{prop}[theorem]{Proposition}
\newtheorem{cor}[theorem]{Corollary}
\theoremstyle{definition}
\newtheorem{definition}[theorem]{Definition}
\theoremstyle{remark}
\newtheorem{remark}[theorem]{Remark}
\newtheorem{example}[theorem]{Example}
\newcommand{\R}{\mathbb R}
\newcommand{\C}{\mathbb C}
\newcommand{\U}{\mathrm U}
\newcommand{\ii}{\mathrm i}
\newcommand{\tr}{\operatorname{tr}}
\newcommand{\diag}{\operatorname{diag}}
\newcommand{\dg}{\operatorname{dg}}
\newcommand{\conv}{\operatorname{conv}}
\newcommand{\re}{\operatorname{Re}}
\newcommand{\im}{\operatorname{Im}}
\newcommand{\rank}{\operatorname{rank}}

\newcommand{\her}{\operatorname{Herm}}

\newcommand{\doi}[1]{\href{https://doi.org/#1}{\nolinkurl{#1}}}
\begin{document}
\thispagestyle{plain}
\begin{center}

{\LARGE\bfseries The Marcus--de Oliveira conjecture for one\\[3pt]
spectrum on a circle or a line\par}

\vspace{13pt}
{\large Huajun Huang\par}
\vspace{5pt}
{\small Department of Mathematics and Statistics, Auburn University\\
Auburn, AL 36849, USA\\[2pt]
Corresponding author\enspace
\href{mailto:huanghu@auburn.edu}{\texttt{huanghu@auburn.edu}}\par}
\end{center}

\begin{abstract}
We prove the Marcus--de Oliveira conjecture for normal matrices of
arbitrary order when the spectrum of either summand lies on a circle
or a line, with no restriction on the other spectrum. The key step
is to derive three commuting Hermitian affine pencils from the
stationarity equations on a Hermitian unitary orbit. When the second spectrum avoids the real axis, rotations about
their common eigenlines at a nonsingular stationary point preserve
the supporting functional exactly. We give two proofs of the
conjecture under the stated spectral hypothesis, one by reflection
and one based on local rigidity. For generic spectral data we
characterize all extremal bases and bound the distance of a
near-extremal basis to this set with exponent $1/2$, which is
optimal in general.
We also obtain a spectral pairing formula for the closed convex
hull of Fredholm determinants of normal operators, including the
case of continuous spectrum in one factor.
\end{abstract}

\noindent{\small\textit{Keywords.} Determinantal conjecture, Marcus--de Oliveira conjecture, determinantal range, unitary orbit, commuting pencils, Fredholm determinant.\par}
\smallskip
\noindent{\small\textit{2020 Mathematics Subject Classification.} Primary 15A15, 15B57. Secondary 15A42, 15A60, 47B10.\par}

\section{Introduction}
Let $A,B\in M_n(\C)$ be normal matrices with eigenvalues
$a_1,\ldots,a_n$ and $b_1,\ldots,b_n$, respectively. Write
\[
  \mathcal D(A,B)=\{\det(A+UBU^*):U\in\U(n)\},\qquad
  P_\pi=\prod_{i=1}^n(a_i+b_{\pi(i)})\quad(\pi\in S_n).
\]
The numbers $P_\pi$ are precisely the values obtained when the two
summands commute. Fiedler \cite{fiedler} showed that for Hermitian
matrices $\mathcal D(A,B)$ is the real interval with endpoints
$\min_\pi P_\pi$ and $\max_\pi P_\pi$. Marcus \cite{marcus} and
de Oliveira \cite{oliveira} independently conjectured the following
extension to normal matrices:
\begin{equation}\label{eq:moc}
        \conv\mathcal D(A,B)=\conv\{P_\pi:\pi\in S_n\}.
\end{equation}
We call the convex hull on the right the \emph{permutation polygon},
including its degenerate cases. Every permutation product occurs, so
the substance of the conjecture is the inclusion of $\mathcal D(A,B)$
in that polygon.

We prove the conjecture under a restriction on just one spectrum.
A \emph{generalized circle} means a circle or a straight line in $\C$.

\begin{theorem}\label{th:main}
If the spectrum of either $A$ or $B$ is contained in a generalized
circle, then \eqref{eq:moc} holds.
\end{theorem}

There is no restriction on the order of the matrices, on spectral
multiplicities, or on the location of the eigenvalues of the other
matrix. In particular, a Hermitian or unitary summand suffices.

\begin{cor}\label{cor:special}
Let $A$ and $B$ be normal matrices of order $n$. Then \eqref{eq:moc} holds
in each of the following cases, with no further condition on $B$:
\begin{enumerate}
\item[\textup{(a)}] $A=\alpha N+\beta I$ with $\alpha,\beta\in\C$ and
$N$ Hermitian or unitary;
\item[\textup{(b)}] $A$ has at most three distinct eigenvalues;
in particular, $A=\beta I+N$ with $N$ normal of rank at most two;
\item[\textup{(c)}] $n\le3$.
\end{enumerate}
\end{cor}
\begin{proof}
In the first case the spectrum is contained in a line or a circle.
Any set of at most three points lies on a generalized circle, which
gives the remaining cases.
\end{proof}

\subsection{The variational method}
For complex spectra, the first-order condition at a support
maximizer concerns a real projection of the determinant; the
complex differential of the determinant need not vanish.
Applying the same fractional linear map to the two lists $a$ and
$-b$ reduces Theorem~\ref{th:main} to the case of a Hermitian matrix $S$ and a
diagonal matrix $T$. We may first assume that the eigenvalues of
$T$ are nonreal. Fix $|\omega|=1$ and, when $S+T$ is invertible, put
\[
 d=\omega\det(S+T),\qquad
 G=\tfrac12\bigl(d(S+T)^{-1}+\bar d(S+T)^{-*}\bigr).
\]
The stationarity condition for $\re d$ on the unitary orbit of $S$
is $[S,G]=0$. Although this does not imply $[S,T]=0$, it leads to
three Hermitian affine pencils $H_r+\lambda C_r$, $r=0,1,2$,
which commute pairwise at each real $\lambda$. They also satisfy a
scalar quadratic identity. More importantly, if $P$ is the
orthogonal projection onto a common eigenline of the three pencils
at some real $\lambda$, then
\begin{equation}\label{eq:introflat}
 \re\bigl(\omega\det(e^{\ii\theta P}S e^{-\ii\theta P}+T)\bigr)
     =\re d\qquad\text{for all }\theta\in\R.
\end{equation}
The identity holds along the entire rotation, not merely to first
or second order. Commuting affine Hermitian families are familiar
in finite-dimensional integrable systems \cite{ys}. Here they arise
from determinant stationarity, and \eqref{eq:introflat} provides the
link with the geometry of the determinantal range.

\begin{figure}[!htbp]
	\centering
	
	\begin{tikzpicture}[scale=0.85, font=\small]
		
		\draw[thick]
		(0,1.5)--(1,3.3)--(3.2,3.5)--(4.3,2.1)
		--(3.6,0.4)--(1,0.2)--cycle;
		
		\filldraw[fill=gray!15,draw=black]
		(0,1.5)
		.. controls (0.6,2.0) and (0.8,2.9) .. (1,3.3)
		.. controls (1.8,2.7) and (2.7,3.0) .. (3.2,3.5)
		.. controls (3.5,2.8) and (3.9,2.5) .. (4.3,2.1)
		.. controls (3.5,1.7) and (3.9,0.9) .. (3.6,0.4)
		.. controls (2.6,0.9) and (1.6,0.6) .. (1,0.2)
		.. controls (0.9,0.8) and (0.5,1.1) .. (0,1.5);
		
		\foreach \x/\y in
		{0/1.5,1/3.3,3.2/3.5,4.3/2.1,3.6/0.4,1/0.2}
		{\fill (\x,\y) circle (1.7pt);}
		
		\draw[dashed] (4.3,-0.1)--(4.3,3.9);
		\draw[->] (4.3,2.1)--(4.9,2.1);
		\node[above] at (4.3,3.9) {$\re z=h$};
		
		\draw[densely dashed,gray] (2.4,0.65)--(2.4,2.85);
		\draw[very thick] (2.4,1.25)--(2.4,2.35);
		\fill (2.4,1.25) circle (2pt);
		\node[right] at (2.4,1.25) {$d$};
		\node[right] at (2.4,2.35) {$d+2\ii\gamma$};
		
		\node at (1.2,1.8) {$\omega\mathcal D$};
		\node[below left] at (1,0.2) {$\omega P_\pi$};
		\node at (2.2,-0.65) {(a)};
		
	\end{tikzpicture}
	\hspace{0.5cm}
	\begin{tikzpicture}[scale=0.85, font=\small]
		
		\draw[->] (-4.4,0)--(0.8,0) node[right] {$\re$};
		\draw[->] (0,-1.9)--(0,1.9) node[above] {$\im$};
		
		\draw[very thick] (-3,-1)--(-3,1);
		\fill (-3,-1) circle (2pt);
		\fill (-3,0) circle (2pt);
		\fill (-3,1) circle (2pt);
		
		\node[above left] at (-3,1) {$-3+\ii$};
		\node[below left] at (-3,-1) {$-3-\ii$};
		\node[below right] at (-3,0) {$-3$};
		
		\node at (-1.8,-2.5) {(b)};
		
	\end{tikzpicture}
	
	\caption{(a) Schematic geometry in the weighted determinant
		plane: the permutation polygon, the determinantal range
		(shaded), a supporting line, and a segment traced by a
		support-preserving rotation through an interior stationary
		value $d$.
		(b) The exact determinantal range in Example~\ref{ex:two}.}
	\label{fig:rotation}
\end{figure}
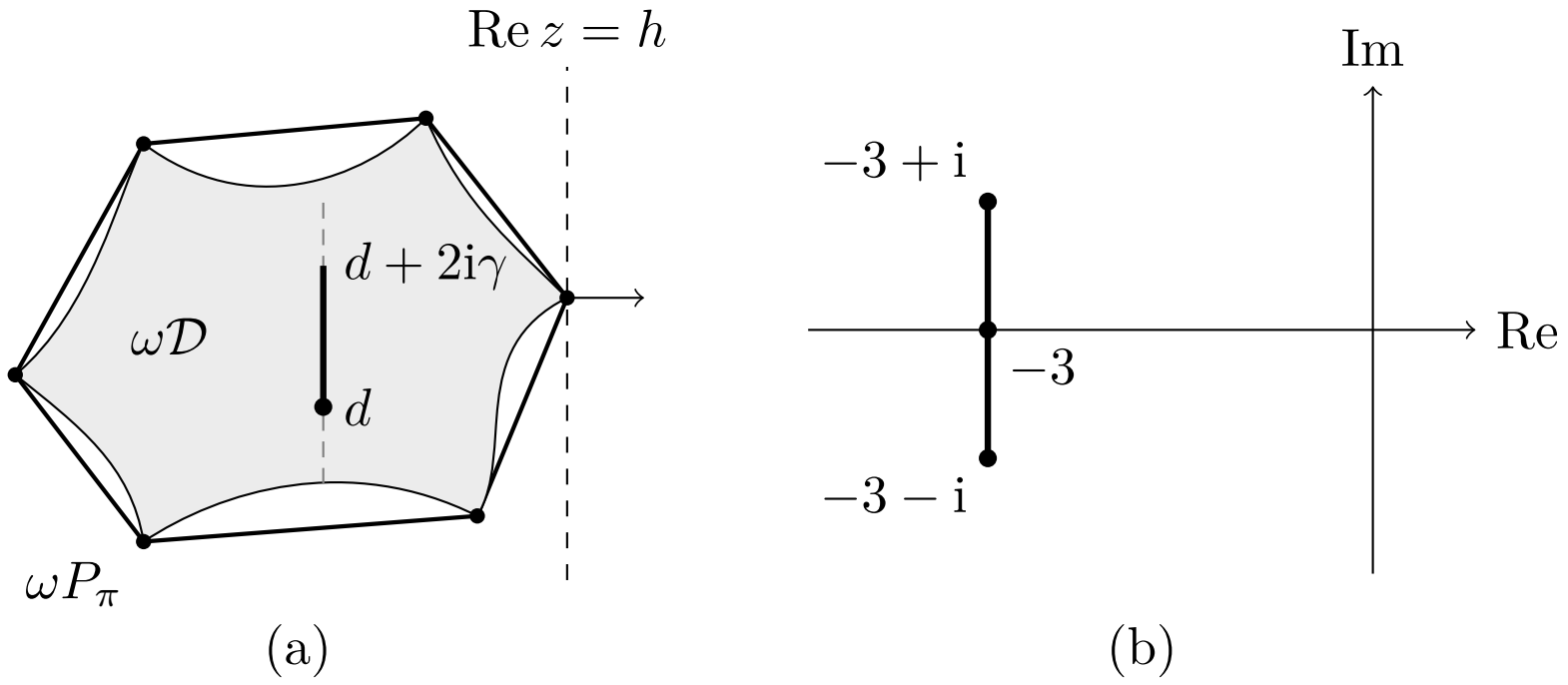

More precisely, Lemma~\ref{lem:phase} shows that along such a
rotation the weighted determinant has the form
$d+\ii\gamma(1-\cos\theta)$ for some real $\gamma$.
Thus its image is a possibly degenerate line segment parallel
to the imaginary axis. Figure~\ref{fig:rotation} illustrates
this phenomenon.

There are two uses of this identity. In the first, we work in an
open set of hypothetical counterexamples and vary the spectral data
to make two diagonal vectors of $G$ independent of the maximizing
basis. Reflections about common eigenlines then force every
maximizing $S$ to be diagonal, giving a contradiction.

When $T$ has no real eigenvalues, the second argument works with
fixed spectral data.
The commuting pencils yield a local rigidity phenomenon: at a
nonsingular local maximizer of a supporting functional, either the
two summands commute or the determinant takes values on a
nondegenerate segment of the corresponding level line arbitrarily
close to the maximizer. In particular, if the determinant is locally
constant on the maximizing level set, then the summands commute.
This is Theorem~\ref{th:rigid}. Together with the almost-everywhere
differentiability of the support function and an argument at a zero
determinant, rigidity yields a second proof of Theorem~\ref{th:main}.
The case where $T$ has real eigenvalues follows by continuity.

\subsection{Relation to earlier work}\label{sec:earlier}
For background on \eqref{eq:moc}, see \cite{huang,survey}.
Earlier geometric cases include a positive definite Hermitian
summand paired with a skew-Hermitian summand \cite{pb86}, related
cases of essentially Hermitian matrices \cite{bkp}, and two unitary
summands \cite{bp88}. Drury's work established the conjecture for two circular spectra,
possibly on different circles, and hence by continuity for two
generalized circles \cite[Theorem~1.2 and Corollary~1.3]{drury1},
\cite{drury2}. The fractional linear reduction used here is part of
this earlier approach. Theorem~\ref{th:main} removes the geometric
restriction on one of the spectra. It also contains the case of an eigenvalue of multiplicity
at least $n-2$, due to Kova\v{c}ec \cite{kovacec}, and the result
of Shitov \cite{shitov}, where one list is real and at most three
entries of the other list are nonreal. The case $n\le3$ was
established by Bebiano, Merikoski and da Provid\^encia \cite{bmp}.

Zheng's October 2026 preprint \cite{zheng} reports a proof of the
conjecture in order four. Petkov's preprint \cite{petkov} reports
spectral-value-independent permutation weights for a spectrum with
three distinct values and a partner with an eigenvalue of
multiplicity at least $n-3$. Such universal weights are a stronger
requirement than \eqref{eq:moc}; see Drury's order-four
counterexample \cite{drurycex}. Neither preprint is used in our proofs.

Drury \cite[Lemmas~1.4--1.5]{drury1} uses curves with zero curvature
at an extreme point and a second-order expansion of the determinant.
See also Mulero-Mart\'inez \cite{mulero} for a recent variational
treatment of support functionals and first-order obstructions.
Our approach uses the commuting pencils to identify rotations that preserve the supporting
functional for the entire parameter interval. In particular the
rigidity argument works with one supporting direction before the
polygonal form of the convex hull is known.

The geometry of the determinantal range has a substantial
literature. Bebiano and Queir\'o \cite{bq} studied corners and
segments joining products related by transpositions. See also
\cite{dc,lps} for sharp points. At a nonzero corner one can
obtain commutation using two supporting directions; this does
not apply at an arbitrary maximizer in a single direction.
Nonconvexity and even failure of simple connectedness have long
been known \cite{beb86,survey}. In order three,
Bebiano, Poon and da Provid\^encia \cite[Theorem~3.3]{bpp88}
characterized convexity through the geometry of the two parity
classes of permutation products.

\subsection{Boundary geometry and an operator extension}\label{sec:further}
The inclusion for an open set of second spectra leads to a
description of its equality cases. Under a genericity condition
on the permutation polygon, holomorphic variation of the second
spectrum shows that the interior of an edge is attained precisely
when the endpoint assignments differ by a transposition. In that
case the extremal bases vary in a single coordinate plane, up to
spectral multiplicities. Proposition~\ref{prop:extremal}
determines all such bases, and Theorem~\ref{th:stability} and
Corollary~\ref{cor:distance} quantify their stability:
the squared Frobenius distance to the extremal bases of an edge
is bounded by a constant times the normalized distance of the
determinant to that edge's supporting line. This order of
approximation cannot be improved in general. These conclusions describe the extremizers and their quantitative
behavior, not just the boundary values.

The finite-dimensional theorem also yields a multiplicative analogue
of the eigenvalue pairing formula for traces of compact normal
operators in conjugate Schatten classes. When $A$ is trace class,
$B$ may even be a bounded normal operator with continuous spectrum.
Under the generalized-circle hypothesis on one spectrum, the
closed convex hull of $\det(I+AUBU^*)$ is determined by products
$\prod_j(1+a_jb_j)$, with spectral multiplicity restrictions specified
in Theorem~\ref{th:fredholm}.

Section~\ref{sec:herm} constructs the pencils and proves the
preservation law. Sections~\ref{sec:finish} and~\ref{sec:rigid}
give the two proofs of the main theorem and the rigidity
theorem. Section~\ref{sec:extremal} concerns the boundary and
stability, and Section~\ref{sec:fredholm} treats Fredholm
determinants.

All matrices are complex of order $n$ unless stated otherwise. We write
$\U(n)$ for the unitary group, $X^*$ for the conjugate transpose,
$[X,Y]=XY-YX$, and $\her X=\frac12(X+X^*)$. For a list
$s=(s_1,\ldots,s_n)$ we put $D_s=\diag(s)$, and $\dg(Z)$ denotes the vector
of diagonal entries of a matrix $Z$. The \emph{orbit} of a normal matrix is
its orbit under unitary conjugation. A \emph{direction} is a complex number
$\omega$ of modulus one, and a point of a compact set
$\mathcal D\subset\C$ is \emph{extreme in the direction $\omega$} if it
maximizes $\re(\omega z)$ over $\mathcal D$. A \emph{common eigenline} of a
family of matrices is a one-dimensional subspace spanned by a
common eigenvector.

\section{Three commuting pencils}\label{sec:herm}

We work first on a Hermitian orbit. The stationarity equations will give
commuting affine pencils, whose common eigenprojections yield the exact
variation formula in Lemma~\ref{lem:phase}.

Write $D_s=\diag(s_1,\ldots,s_n)$ with $s_i\in\R$. Throughout this
section
\[
 S=VD_sV^*,\quad T=\diag(t_1,\ldots,t_n)=X+\ii Y,\quad
 t_j=x_j+\ii y_j,\quad V\in\U(n),
\]
where $X,Y$ are real diagonal and $Y$ is invertible. Repetitions in
either list are allowed. Fix $|\omega|=1$ and put
\[
 M=S+T,\qquad d=\omega\det M=u+\ii v,\qquad
 L=dM^{-1},\qquad G=\her L .
\]
We use the last two matrices only when $d\ne0$.
Stationarity always refers to the real function $S\mapsto\re d$
on the orbit of $D_s$.

\begin{lemma}\label{lem:station}
Suppose $d\ne0$. Then $S$ is stationary if and only if $[S,G]=0$.
At such a point,
\[
                         [T,L]=[T,L]^* .
\]
\end{lemma}
\begin{proof}
For Hermitian $P$, differentiate along
$S(\theta)=e^{\ii\theta P}S e^{-\ii\theta P}$. By Jacobi's formula the
differential of $d$ is $\dot d=\tr(L\,\dot S)$, and $\re\tr(LH)=\tr(GH)$ for
every Hermitian matrix $H$. Since $\dot S=\ii[P,S]$ is Hermitian, we get at
zero
\[
 \frac{d}{d\theta}\re d(\theta)=
       \tr G\,\ii[P,S]=\ii\tr P[S,G].
\]
The derivative vanishes for every Hermitian $P$ if and only if
$\ii[S,G]=0$, since this matrix is itself Hermitian and the trace
pairing on Hermitian matrices is nondegenerate. These curves
give all tangent directions to the orbit. Next, $L$ commutes with
$M=S+T$, so
$[T,L]=-[S,L]=-[S,L-G]$. Here $L-G$ is skew-Hermitian and $S$ is Hermitian,
so the commutator is Hermitian.
\end{proof}

To see how to use the first commutation relation, observe that
\begin{equation}\label{eq:basic}
 M^*GM=\tfrac12(dM^*+\bar d M)=u(S+X)+vY .
\end{equation}
This identity holds wherever $M$ is invertible. At a stationary
point, its left side can be expanded using $SG=GS$. Moving
$u(S+X)$ to the left gives
\begin{equation}\label{eq:eH}
 \mathcal E(H)=vY,\qquad
 \mathcal E(Z)=Z_2+T^* Z_1+Z_1T+T^*Z_0T ,
\end{equation}
where $Z$ denotes a triple of matrices and
\begin{equation}\label{eq:H}
       (H_0,H_1,H_2)=(G,\,SG-uI/2,\,SGS-uS).
\end{equation}
Thus the $H_r$ are commuting Hermitian matrices. We will pair them
with a second triple, determined entirely by $T$,
\begin{equation}\label{eq:C}
       (C_0,C_1,C_2)=(Y^{-1},\,-XY^{-1},\,(X^2+Y^2)Y^{-1}).
\end{equation}
The reason for this choice is the cancellation in
\eqref{eq:cancel} below.

\begin{lemma}\label{lem:pencil}
Let $S$ be stationary with $d\ne0$. The matrices
$A_r(\lambda)=H_r+\lambda C_r$, $0\le r\le2$, are Hermitian, commute pairwise
for each real $\lambda$ and satisfy
\begin{equation}\label{eq:quad}
      A_0(\lambda)A_2(\lambda)-A_1(\lambda)^2
                  =(\lambda^2+v\lambda-u^2/4)I .
\end{equation}
Moreover,
\begin{align}
 [T,L]&=\ii\big([C_0,H_2]-[C_1,H_1]\big),\label{eq:comm}\\
 \mathcal E([P,C])&=0\quad\text{for every matrix }P,\qquad
                  [P,C]_r=[P,C_r].\label{eq:cancel}
\end{align}
Finally, let $c_j=(1,-x_j,|t_j|^2)/y_j$ be the triple of diagonal
entries of $(C_0,C_1,C_2)$ at $j$. Then for all $j,k$ with $t_j\ne t_k$,
\begin{equation}\label{eq:off}
 (H_{0,jk},H_{1,jk},H_{2,jk})
     =\eta_{jk}(c_j-c_k),\qquad
 \eta_{jk}=\frac{\ii y_jy_k L_{jk}}{\overline{t_j-t_k}} .
\end{equation}
All of this holds in every orthonormal basis in which $T$ is diagonal;
in particular, when $T$ has repeated eigenvalues, \eqref{eq:off} holds for
the blocks of the $H_r$ and of $L$ between two different eigenspaces of
$T$.
\end{lemma}

\begin{proof}
By \eqref{eq:H} the $H_r$ are Hermitian and commute, and the $C_r$ are
real diagonal matrices; hence each $A_r(\lambda)$ is Hermitian. We first
prove \eqref{eq:off}.
Put $\Delta=t_j-t_k$. By Lemma~\ref{lem:station},
\[
 \overline{L_{kj}}=-\frac{\Delta}{\bar\Delta}L_{jk},\qquad
 G_{jk}=\frac{-\ii(y_j-y_k)}{\bar\Delta}L_{jk}.
\]
Also $SL=dI-TL$ and $SL^*=\bar d I-T^*L^*$. Hence
\[
 H_1=uI/2-(TL+T^*L^*)/2,\qquad
 H_{1,jk}=\frac{t_j\bar t_k-\bar t_jt_k}{2\bar\Delta}L_{jk}.
\]
These are the first two coordinates of \eqref{eq:off}. For the
third, the linear form
\[
   (z_0,z_1,z_2)\longmapsto
       z_2+(\bar t_j+t_k)z_1+\bar t_j t_k z_0
\]
takes the same value $\ii(\bar t_j-t_k)$ at $c_j$ and $c_k$.
Since the $(j,k)$ entry of \eqref{eq:eH} vanishes, the fact that
$z_2$ has coefficient one gives the third coordinate. The same evaluation
proves \eqref{eq:cancel} entry by entry, also when $t_j=t_k$.

For $t_j\ne t_k$ the $(j,k)$ entry of $[C_r,H_s]$ is, by \eqref{eq:off},
\[
   [C_r,H_s]_{jk}=(c_j-c_k)_r\,H_{s,jk}=\eta_{jk}\,(c_j-c_k)_r\,(c_j-c_k)_s ,
\]
which is symmetric in $r$ and $s$. For equal $t_j,t_k$ both
entries vanish because the $C_r$ are scalar on each eigenspace
of $T$. Hence $[C_r,H_s]=[C_s,H_r]$ for all $r,s$, and the pencils
commute:
\[
 [A_r(\lambda),A_s(\lambda)]=[H_r,H_s]
       +\lambda\bigl([C_r,H_s]-[C_s,H_r]\bigr)+\lambda^2[C_r,C_s]=0 .
\]
For $q(z)=z_0z_2-z_1^2$ one has
\[
       q(c_j)=1,\qquad q(c_j-c_k)=-\frac{|t_j-t_k|^2}{y_jy_k}.
\]
The $(j,k)$ entry on the right of \eqref{eq:comm} is therefore
$\ii\eta_{jk}q(c_j-c_k)=\Delta L_{jk}$ for distinct eigenvalues,
and both sides vanish otherwise.

It remains to prove \eqref{eq:quad}. Since $G$ commutes with $S$,
\[
 H_0H_2-H_1^2=-u^2 I/4,
 \qquad C_0C_2-C_1^2=I.
\]
The linear coefficient is
\[
               H_0C_2+C_0H_2-H_1C_1-C_1H_1 .
\]
Its $(j,k)$ entry for $t_j\ne t_k$ is
$\eta_{jk}(q(c_j)-q(c_k))=0$. On a block where $T=t_jI$ it is the
corresponding block of $\mathcal E(H)/y_j$, hence $vI$.
\end{proof}

\begin{remark}\label{rem:hyperbolic}
For $t=x+\ii y$ with $y\ne0$, the vector $c(t)=y^{-1}(1,-x,|t|^2)$ is the
coefficient vector of the real binary quadratic form
$y^{-1}(\xi-t\zeta)(\xi-\bar t\zeta)=y^{-1}(\xi^2-2x\xi\zeta+|t|^2\zeta^2)$
in two indeterminates $\xi,\zeta$, and
$q(z)=z_0z_2-z_1^2$ is the determinant of such a form. The two evaluations
of $q$ in the proof,
\[
   q(c(t))=1,\qquad q\bigl(c(t)-c(t')\bigr)=-\frac{|t-t'|^2}{\im t\,\im t'} ,
\]
say that $t\mapsto c(t)$ maps the upper and the lower half-plane onto the
two sheets of the hyperboloid $q=1$, and that
$q(c(t)-c(t'))=2-2\cosh\varrho(t,t')$ for $t,t'$ in the same half-plane,
where $\varrho$ is the hyperbolic distance, given by
$\cosh\varrho(t,t')=1+|t-t'|^2/(2\im t\,\im t')$. This explains the choice
\eqref{eq:C}. A binary quadratic form has three coefficients, which is why
three pencils appear, and \eqref{eq:quad} says that the discriminant expression $A_0A_2-A_1^2$ is a scalar operator.
\end{remark}

\begin{remark}
For simple $T$, equation \eqref{eq:off} has the familiar form
$H_r=D_r+[C_r,K]$ with $D_r$ diagonal and one skew-Hermitian
matrix $K$ for all three indices. Indeed set $K_{jk}=\eta_{jk}$
for $j\ne k$ and $K_{jj}=0$; this matrix is skew-Hermitian because
$\overline{\eta_{kj}}=-\eta_{jk}$ by Lemma~\ref{lem:station}. See Yuzbashyan and Shastry
\cite[eqs.~(3)--(4)]{ys} for this parametrization of commuting
linear families. Here the determinant supplies both the family
and the additional identity \eqref{eq:cancel}.
\end{remark}
\subsection{Rotations of a common eigenline}
A real function with zero first and second derivatives at a point
need not be constant. Along the rotations below, the determinant
has only three Fourier coefficients.

We begin with an elementary fact, which uses neither stationarity nor any
property of $S$ and $T$.

\begin{lemma}\label{lem:fourier}
Let $S$ and $T$ be arbitrary complex matrices of order $n$, and let $P$ be
a rank-one orthogonal projection. Then there are complex numbers $a,b,c$
such that
\[
   \det\bigl(e^{\ii\theta P}S e^{-\ii\theta P}+T\bigr)
        =a+b\cos\theta+c\sin\theta\qquad(\theta\in\R).
\]
\end{lemma}
\begin{proof}
For $z=e^{\ii\theta}$ put $W=I+(z-1)P=e^{\ii\theta P}$, so that $\det W=z$
and $W^*=W^{-1}$. Multiplication on the right by $W$ gives
\[
       \det(WSW^*+T)=z^{-1}\det\big(S+T+(z-1)(PS+TP)\big).
\]
The matrix $PS+TP$ has rank at most two. Hence the last determinant is a
polynomial of degree at most two in $z$, and the left side is a linear
combination of $z^{-1}$, $1$ and $z$.
\end{proof}
\begin{lemma}\label{lem:phase}
Let $S$ be stationary with $d\ne0$. Suppose a rank-one orthogonal
projection $P$ commutes with $A_r(\lambda)$ for $r=0,1,2$ at a
single real $\lambda$. Then \eqref{eq:introflat} holds. In fact, for
some real $\gamma$,
\[
 \omega\det(e^{\ii\theta P}S e^{-\ii\theta P}+T)
             =d+\ii\gamma(1-\cos\theta).
\]
\end{lemma}
\begin{proof}
Keep $P$ fixed, write $\delta(\theta)$ for the left side, so that
$\delta(0)=d$, and denote derivatives at zero by dots.
By Lemma~\ref{lem:fourier},
$\delta(\theta)=a+b\cos\theta+c\sin\theta$ with complex $a,b,c$. We shall
prove that $c=0$ and $\re b=0$. Then $a=d-b$ and
$\delta(\theta)=d-b(1-\cos\theta)$, which is the assertion with
$\gamma=\ii b\in\R$. At $\theta=\pi$ the rotation is the reflection
$W=I-2P$, so that $2\ii\gamma=\omega\det(WSW^*+T)-d$.

\emph{The first derivative.} For any $r,s$,
\[
   \tr P[C_r,H_s]=\tr P[C_r,H_s+\lambda C_s]=0 ,
\]
because the $C_r$ commute with one another and $P$ commutes with
$A_s(\lambda)$. By \eqref{eq:comm} the complex derivative vanishes,
\begin{equation}\label{eq:first}
         \dot d=\ii\tr P[S,L]=-\ii\tr P[T,L]=0 .
\end{equation}
Here we used that $\dot d=\tr(L\,\dot S)$ with $\dot S=\ii[P,S]$, and
that $L$ commutes with $S+T$. Since $c=\dot\delta(0)=\dot d$, this is $c=0$.

\emph{The derivative of $G$.} We next show that
\begin{equation}\label{eq:Gdot}
                      \dot G=\ii[P,G].
\end{equation}
The matrix $G(\theta)=\her\bigl(\delta(\theta)(S(\theta)+T)^{-1}\bigr)$
is defined and differentiable near $\theta=0$, because $d\ne0$.
Differentiating \eqref{eq:basic} and using \eqref{eq:first} gives
\begin{equation}\label{eq:Gdot-eq}
    M^*\dot G M+\dot S GM+M^*G\dot S-u\dot S=0.
\end{equation}
Because $M$ is invertible, \eqref{eq:Gdot-eq} has exactly one solution
$\dot G$. Substitute $\ii[P,G]$ for $\dot G$ and use $\dot S=\ii[P,S]$.
Expansion of $M=S+T$ and the commutator product rule give
\begin{align*}
 &M^*\ii[P,G]M+\ii[P,S]GM+M^*G\ii[P,S]-u\ii[P,S]\\
 &\quad=\ii[P,SGS-uS]+\ii[P,SG]T
          +T^*\ii[P,GS]+T^*\ii[P,G]T\\
 &\quad=\mathcal E(\ii[P,H]).
\end{align*}
In the last equality we used $SG=GS$ at $\theta=0$; no stationarity
assumption is made elsewhere along the rotation. Since $P$ commutes
with $H_r+\lambda C_r$, the final expression is
$-\lambda\mathcal E(\ii[P,C])=0$ by \eqref{eq:cancel}. This proves
\eqref{eq:Gdot}.

\emph{The second derivative.} The first derivative of the real objective
for small $\theta$ is
$\ii\tr P[S(\theta),G(\theta)]$, by the computation in the proof of
Lemma~\ref{lem:station}. Its derivative at zero is
\[
 \ii\tr P\big([\ii[P,S],G]+[S,\ii[P,G]]\big)
                  =-\tr P[P,[S,G]]=0 ,
\]
where we used \eqref{eq:Gdot}, the Jacobi identity, and $[S,G]=0$.
Thus $\re\ddot\delta(0)=0$. Since $\ddot\delta(0)=-b$, we obtain
$\re b=0$.
\end{proof}

\begin{example}\label{ex:two}
A two-dimensional example shows the rotation at work. Take
\[
    S=\begin{pmatrix}0&1\\1&0\end{pmatrix},\qquad
    T=\diag(\ii,2\ii),\qquad \omega=1 .
\]
The determinant on the orbit is $-3+\ii S_{11}$, with $S_{11}$
denoting the first diagonal entry of the moving matrix. Thus $\re d$
is constant, every point of the orbit is stationary, and the range is the
segment $[-3-\ii,-3+\ii]$. At the
displayed point we have $d=-3$,
$G=\left(\begin{smallmatrix}0&-1\\-1&0\end{smallmatrix}\right)$,
$C_0=\diag(1,\tfrac12)$ and
$A_0(4)=\left(\begin{smallmatrix}4&-1\\-1&2\end{smallmatrix}\right)$.
If $P$ is the projection onto the eigenline of its larger eigenvalue
$3+\sqrt2$, the reflection
$I-2P$ conjugates $S$ to $\diag(-1,1)$. Lemma~\ref{lem:phase} gives
the determinant along the rotation as $-3-\ii(1-\cos\theta)/2$.
In particular the initial velocity vanishes and the rotation still
traces a nondegenerate segment.
\end{example}

\begin{remark}\label{rem:hyp}
The Hermitian hypothesis enters at two distinct points. First, in
Lemma~\ref{lem:station}: for a normal matrix $S$ the same computation
shows only that stationarity is equivalent to $[S,L]=[S,L]^*$, and this no
longer gives a Hermitian matrix that commutes with $S$. Second, in the
passage from \eqref{eq:basic} to \eqref{eq:eH}: the identity
$M^*GM=\frac12(dM^*+\bar dM)$ holds for every invertible $M$, but its
expansion uses $M^*=S+T^*$. For a normal $S$ one has $M^*=S^*+T^*$, the left
side involves $S^*GS$, $S^*GT$ and $T^*GS$, and the argument that produced
the commuting triple \eqref{eq:H} is no longer available. For a general normal first summand this construction of the pencils
and the proof of Lemma~\ref{lem:phase} therefore break down.
Lemma~\ref{lem:fourier} still applies, but alone gives
no control of the coefficients $b$ and $c$.

The first stationarity relation can actually fail on a general normal
orbit. For example, let $z=1+\ii$ and set
\[
 S=\ii\begin{pmatrix}0&1\\1&0\end{pmatrix}\oplus\diag(3,4),
 \qquad T=\diag(z,2z,3z,4+5\ii).
\]
Both spectra fail to lie on a generalized circle: the points $\ii,-\ii$
force the center of any circle containing them to be real, and the
points $3,4$ would force its center to be $7/2$, which is incompatible
with its radius; the first three entries of $T$ lie on a line that
omits its fourth entry. Put $F=(3+3z)(8+5\ii)$ and
$\omega=\overline{zF}/|zF|$. The first block of $S+T$ has determinant
$2z^2+1\ne0$ and
\[
 L_{[2],[2]}=\omega F\begin{pmatrix}2z&-\ii\\-\ii&z\end{pmatrix}.
\]
The only potentially nonzero block of $[S,L]$ is
$\omega Fz\left(\begin{smallmatrix}0&-\ii\\\ii&0\end{smallmatrix}\right)$,
which is Hermitian. Thus $S$ is stationary on its normal orbit. But
$G_{11}-G_{22}=\re(\omega Fz)=|zF|>0$, so $[S,G]\ne0$.
The obstruction is to the method: it is not a counterexample to
the conjecture.
The generalized-circle hypothesis is used to reach the Hermitian
case by the fractional linear change of variables in
Lemma~\ref{lem:mobius}.

\emph{The second summand has no real eigenvalues.} This makes $Y$
invertible and is needed to define the triple \eqref{eq:C}. For
Theorem~\ref{th:main} it is harmless, since it is removed by a perturbation
of the spectra in Section~\ref{sec:finish}; it remains among the hypotheses
of Theorem~\ref{th:rigid}.

\emph{The value is nonzero.} The matrices $L$ and $G$ are defined only
where $d\ne0$. In the first proof of Theorem~\ref{th:main} this is arranged
by a perturbation; in the second proof the value zero is treated
separately in Lemma~\ref{lem:zero-sector}.

We do not know whether the pencils have an analogue when the first
spectrum lies on another real algebraic curve, for instance on a conic;
see Section~\ref{sec:questions}.
\end{remark}

\section{Reflections and the convex hull}\label{sec:finish}

This section proves Theorem~\ref{th:main}. Lemma~\ref{lem:mobius} reduces
it to a Hermitian first summand. Lemma~\ref{reflection} shows that the
maximizers are diagonal as soon as two diagonal vectors do not depend on
the maximizer, and a perturbation of the spectra produces a hypothetical
counterexample with this property.

\begin{lemma}\label{lem:mobius}
Let $a,b\in\C^n$, and let
$\phi(w)=(\alpha w+\beta)/(\gamma w+\delta)$ with
$\alpha\delta-\beta\gamma\ne0$ be a fractional linear transformation whose
pole is none of the numbers $a_i$, $-b_j$. Put $a_i'=\phi(a_i)$ and
$b_j'=-\phi(-b_j)$. Then for every $U\in\U(n)$ and every $\pi\in S_n$,
\begin{align*}
 \det\bigl(\diag(a')+U\diag(b')U^*\bigr)&=\mu\det\bigl(\diag(a)+U\diag(b)U^*\bigr),\\
 \prod_i\bigl(a_i'+b'_{\pi(i)}\bigr)&=\mu\prod_i\bigl(a_i+b_{\pi(i)}\bigr),
\end{align*}
where
\[
  \mu=(\alpha\delta-\beta\gamma)^n\prod_i(\gamma a_i+\delta)^{-1}
        \prod_j(\delta-\gamma b_j)^{-1}\ne0 .
\]
Consequently \eqref{eq:moc} holds for the spectra $(a,b)$ if and only if
it holds for $(a',b')$.
\end{lemma}
\begin{proof}
For diagonal
$A,B$ and the matrix $\Sigma=(a_i+b_j)_{i,j}$ we have
\[
        \det(A+UBU^*)=\frac{\det(\Sigma\circ U)}{\det U},
\]
since the entrywise product $\Sigma\circ U$ equals $AU+UB$. Moreover
\[
 \phi(a_i)-\phi(-b_j)=
 \frac{(\alpha\delta-\beta\gamma)(a_i+b_j)}
      {(\gamma a_i+\delta)(-\gamma b_j+\delta)} .
\]
Replacing $a_i,b_j$ by $\phi(a_i),-\phi(-b_j)$ therefore scales
each row and column of $\Sigma$ by nonzero factors. The determinant and
every permutation product acquire the same nonzero multiplier, which
is $\mu$. Multiplication by $\mu$ maps convex sets to convex sets, so the
inclusion of the range in the permutation polygon is preserved.
\end{proof}

For the rest of this section the first summand is Hermitian, and we
use the notation of Section~\ref{sec:herm}.
In Lemma~\ref{reflection} we take the $s_i$ distinct and the $y_j$ nonzero and
pairwise distinct. For a matrix $Z$ write $\dg(Z)$ for its diagonal
vector. A maximizer means a global maximizer of $\re d$ at the fixed
spectral data and support direction.

\begin{lemma}\label{reflection}
Suppose that $\max_V\re d\ne0$ and that each of the vectors
\[
                       \dg(G),\qquad \dg(V^*GV)
\]
is the same for all maximizers $V$. Then every maximizing $S$ is
diagonal.
\end{lemma}
\begin{proof}
By stationarity $V^*GV$ commutes with $D_s$. Simplicity of $D_s$
makes $V^*GV$ diagonal, so this entire matrix is common to the
maximizers. Fix one of them, $V$. Since $C_0$ has simple spectrum,
$G+\lambda C_0$ has simple spectrum for all sufficiently large
positive $\lambda$. Fix such a $\lambda$. Every eigenprojection
$P$ of $G+\lambda C_0$ commutes with the other two pencils at
$\lambda$. Lemma~\ref{lem:phase} shows that $WV$ is a maximizer
for $W=I-2P$.

Let $G'$ be the matrix at $WV$. Equality in the moving basis gives
$G'=WGW^*$, and equality in the fixed basis gives
$\dg(WGW^*)=\dg(G)$. Since $W$ commutes with $G+\lambda C_0$,
\[
                 \dg(WC_0W^*)=\dg(C_0).
\]
Indeed, unitary invariance of the Frobenius norm gives
\[
 \|WC_0W^*\|_F^2=\|C_0\|_F^2
                  =\sum_j |(WC_0W^*)_{jj}|^2 .
\]
The off-diagonal entries of $WC_0W^*$ therefore vanish, so
$WC_0W^*=C_0$. Simplicity of $C_0$ implies
that $W$ and $P$ are diagonal. Applying this to every eigenline
shows that $G$ is diagonal. Now $G_{jk}=-\ii(y_j-y_k)L_{jk}/
\overline{(t_j-t_k)}$ for $j\ne k$, so $L$ is diagonal as well.
Since $S=dL^{-1}-T$, this proves the assertion.
\end{proof}

\begin{proof}[Proof of Theorem~\ref{th:main}]
Since $\det(A+UBU^*)=\det(B+U^*AU)$, we may assume that the spectrum of $A$
lies on a generalized circle. Choose a fractional linear transformation
$\phi$ that maps this generalized circle onto the extended real line and
whose pole avoids the two finite lists $a$ and $-b$; if the generalized
circle is a line, $\phi$ may be taken affine. By Lemma~\ref{lem:mobius} it
suffices to prove the theorem when $a$ is real. The inclusion
$\conv\{P_\pi\}\subseteq\conv\mathcal D(A,B)$ is trivial. Writing $s$ for
$a$ and $t$ for $b$, and conjugating the sum by $U^*$, we have to prove
the following statement: \emph{for all $s\in\R^n$, $t\in\C^n$ and
$V\in\U(n)$, the number $\det(VD_sV^*+D_t)$ lies in the convex hull of the
products $P_\pi(s,t)=\prod_j(s_{\pi(j)}+t_j)$.}

\emph{Reduction to an open set of counterexamples.} For a direction $\omega$ put
\begin{align*}
 F(s,t;V)&=\re\bigl(\omega\det(VD_sV^*+D_t)\bigr),\\
 f(s,t)&=\max_{V\in\U(n)}F(s,t;V),\qquad
 g(s,t)=\max_{\pi\in S_n}\re\bigl(\omega P_\pi(s,t)\bigr).
\end{align*}
Both $f$ and $g$ are continuous on $\R^n\times\C^n$; for $f$ this follows
from the compactness of $\U(n)$. If the statement fails, the separation
theorem in the plane gives a direction $\omega$ and a point at which
$f>g$. Fix this $\omega$. Then $\Omega=\{f>g\}$ is a nonempty open subset
of $\R^n\times\C^n$.

\emph{Generic spectral data.} We claim that $\Omega$ contains a nonempty open
set $\Omega_1$ on which the $s_i$ are distinct, the numbers $y_j=\im t_j$
are distinct and nonzero, and $f\ne0$. The first two conditions hold on an
open dense set. Suppose that $f$ vanished identically on a ball
$\mathcal B\subset\Omega$ with center $(s,t)$, and let $S=VD_sV^*$ with
$V$ a maximizer at the center. For small $z\in\C$ the point
$(s,t+z(1,\ldots,1))$ lies in $\mathcal B$, so
\[
 \re\bigl(\omega\det(S+D_t+zI)\bigr)\le f\bigl(s,t+z(1,\ldots,1)\bigr)=0
      =\re\bigl(\omega\det(S+D_t)\bigr).
\]
Thus the real part of a nonconstant polynomial in $z$ has a local maximum
at $z=0$, which the maximum principle forbids. Hence $f$ is nonzero at
some point of every ball in $\Omega$, and by continuity on a smaller ball.
This proves the claim.

\emph{Equalizing the diagonals.} Fix a point
$(s^\circ,t^\circ)\in\Omega_1$. Write $t=x+\ii y$ and
$p=(s,x)\in\R^{2n}$, and keep $y=y^\circ$ fixed. Choose $\rho>0$ such that
the closed ball $\bar{\mathcal B}=\{p:|p-p^\circ|\le\rho\}$, with
$y=y^\circ$, lies in $\Omega_1$, and choose
$\kappa>2\rho^{-2}\max_{\bar{\mathcal B}}|f|$. On the sphere
$|p-p^\circ|=\rho$ the function
\[
     \Phi(p)=f(p)-\kappa|p-p^\circ|^2
\]
is smaller than $\Phi(p^\circ)$, so $\Phi$ attains its maximum over
$\bar{\mathcal B}$ at an interior point $p_*$. Let $V$ be any maximizer at
$p_*$. For $p\in\bar{\mathcal B}$,
\[
 F(p;V)-\kappa|p-p^\circ|^2\le\Phi(p)\le\Phi(p_*)
          =F(p_*;V)-\kappa|p_*-p^\circ|^2 .
\]
The left side is a polynomial in $p$ with a maximum at the interior point
$p_*$, so its gradient vanishes there. Now
$\partial F/\partial s_i=(V^*GV)_{ii}$ and
$\partial F/\partial x_j=G_{jj}$, because the differential of $d$ is
$\tr(L\,\cdot\,)$ and $\re\tr(LH)=\tr(GH)$ for Hermitian $H$. Therefore
\[
       \big(\dg(V^*GV),\dg(G)\big)=\nabla_p F(p_*;V)=2\kappa(p_*-p^\circ).
\]
The right side does not depend on $V$. Only the functions
$F(\,\cdot\,;V)$ with $V$ fixed were differentiated; $f$ itself need not
be differentiable.

At $p_*$ the hypotheses of
Lemma~\ref{reflection} hold: the $s_i$ are distinct, the $y_j$ are
distinct and nonzero, $f(p_*)\ne0$, and the two diagonal vectors are the
same for all maximizers. Hence every maximizing $S$ is diagonal. For a
diagonal $S$ in the orbit of $D_s$ the determinant is one of the products
$P_\pi$, so $f(p_*)\le g(p_*)$. This contradicts $p_*\in\Omega$.
\end{proof}

\section{Rigidity at a local extremum}\label{sec:rigid}

We return to the Hermitian orbit of $\diag(s)$, allowing arbitrary
multiplicities in both lists. Write $d(S)=\omega\det(S+T)$ with
$|\omega|=1$. The following result concerns a neighborhood of a single point
of the orbit. It requires no information about the convex hull
of the determinantal range. Replacing $\omega$ by $-\omega$ gives
the corresponding result for a local minimizer.

\begin{theorem}[Local rigidity]\label{th:rigid}
Let $S$ be Hermitian and $T$ be diagonal with no real eigenvalues.
Suppose that $S$ is a local maximizer of $\re d$ on its unitary
orbit and that $d(S)\ne 0$. If $ST\ne TS$, then for every
neighborhood $\mathcal N$ of $S$ in its unitary orbit, the set
\[
\{d(S'): S'\in\mathcal N,\ \re d(S')=\re d(S)\}
\]
contains a nondegenerate line segment with endpoint $d(S)$.
\end{theorem}

The following consequence is the form in which the theorem is used.

\begin{cor}\label{cor:rigid}
Let $s\in\R^n$, let $T$ be diagonal with no real eigenvalues and fix
a direction $\omega$. If all global maximizers of $\re d$ on the
unitary orbit of $\diag(s)$ have the same nonzero determinant
$\det(S+T)$, then every such $S$ commutes with $T$. The common
determinant is a permutation product $\prod_j(s_{\pi(j)}+t_j)$.
\end{cor}

\begin{proof}
A global maximizer $S$ is a local maximizer with $d(S)\ne0$. If $ST\ne TS$,
Theorem~\ref{th:rigid} provides points $S'$ of the orbit with
$\re d(S')=\re d(S)$ and $d(S')\ne d(S)$. These are global maximizers with
a different determinant, contrary to the hypothesis. Hence $ST=TS$. Then
$S$ preserves each eigenspace of $T$, so a unitary matrix that commutes
with $T$ diagonalizes $S$. Since the eigenvalues of $S$ are the $s_i$, the
determinant of $S+T$ is a permutation product.
\end{proof}

We give the local argument because it explains how the variation of
the imaginary part along a level of the real part detects a failure
of commutation. Example~\ref{ex:two} shows the segment of
Theorem~\ref{th:rigid} in the simplest case.

\subsection{Proof of Theorem~\ref{th:rigid}}
Lemmas~\ref{lem:adapted}, \ref{lem:reflect} and~\ref{lem:speed} below hold
at every stationary point with $d\ne0$. Lemmas~\ref{lem:balance}
and~\ref{lem:finite} use the assumption, to be refuted, that $d$ is locally
constant on the level.

\emph{Notation.} Decompose the space into the eigenspaces of $T$, with distinct
eigenvalues $t_a=x_a+\ii y_a$ indexed by $a$ and projections $E_a$.
Subscripts $a,b$ on matrices denote blocks. For a point $S$ of the
orbit with $d=d(S)\ne0$ we set
\[
 R=(S+T)^{-1},\qquad L=dR,\qquad G=\her L,\qquad
 Y=(T-T^*)/(2\ii).
\]
At a stationary point the formulas of
Lemma~\ref{lem:pencil} hold across distinct blocks, with
\[
 c_a=y_a^{-1}(1,-x_a,|t_a|^2),\qquad
 \eta_{ab}=\frac{\ii y_a y_b}{\overline{t_a-t_b}}\,L_{ab}.
\]
Within one block the $C_r$ are scalar, so the commutator and
cancellation identities require no within-block entry formula.
The vectors $c_a$ are distinct, even if some of the $y_a$ coincide.
When an orthonormal basis $e_1,\ldots,e_n$ adapted to the eigenspaces
of $T$ has been chosen, $b(j)$ denotes the block that contains $e_j$, the
numbers $t_j$ and $y_j$ are the eigenvalue of $T$ at $e_j$ and its
imaginary part, and matrix entries are taken in this basis. Thus
$\eta_{jk}=\ii y_jy_kL_{jk}/\overline{(t_j-t_k)}$ when $b(j)\ne b(k)$.

\begin{lemma}\label{lem:adapted}
Let $S$ be a stationary point with $d\ne0$. There are a sequence
$h_m\downarrow0$, an orthonormal basis $e_1,\ldots,e_n$ and, for each $m$,
an orthonormal basis $v_1(h_m),\ldots,v_n(h_m)$ of joint eigenvectors of
the three matrices $C_r+h_mH_r$, $r=0,1,2$, with $v_k(h_m)\to e_k$, such
that the following hold, where $h$ runs through the sequence.
\begin{enumerate}
\item[\textup{(i)}] Each $e_k$ lies in one eigenspace of $T$ and is an
eigenvector of the block $R_{bb}$, $b=b(k)$. Thus every block $R_{bb}$ is
diagonal in the basis $(e_k)$.
\item[\textup{(ii)}] For every block $a\ne b(k)$,
$E_av_k(h)=-h\,\eta_{ab(k)}\,e_k+o(h)$.
\item[\textup{(iii)}] $\|E_{b(k)}v_k(h)\|=1-O(h^2)$.
\end{enumerate}
\end{lemma}
\begin{proof}
For $h>0$ the matrices $C_r+hH_r=hA_r(1/h)$ are Hermitian and commute,
by Lemma~\ref{lem:pencil}. Hence we may take a joint orthonormal eigenbasis of $C_r+hH_r$,
$r=0,1,2$. Pass to a sequence $h\downarrow0$ along which these
bases converge. Each limiting basis vector $v$ is a joint eigenvector
of $C_0,C_1,C_2$. Since the triples $c_a$ are distinct, $v$ belongs to a single
block, say $b$. If $v(h)\to v$ is its approximating vector with
eigenvalue $\lambda_r(h)$ in the $r$th pencil, then
\[
 E_b H_r v(h)
    =\frac{\lambda_r(h)-c_{b,r}}h E_bv(h).
\]
Taking the inner product with $E_bv(h)$ first shows that the scalar
quotient has a limit, because $E_bv(h)\to v$. Thus $v$ is an eigenvector of every
$(H_r)_{bb}$. Since
\[
 (H_0)_{bb}=\her L_{bb},\qquad
 (H_1)_{bb}=\tfrac12\re d\, I-\her(t_b L_{bb}),
\]
and $y_b\ne0$, the limiting basis diagonalizes both Hermitian
parts of $L_{bb}$, hence $R_{bb}$. Indeed, if $L_{bb}=L'+\ii L''$ with
$L',L''$ Hermitian, then $\her(t_bL_{bb})=x_bL'-y_bL''$. This proves (i).
Projecting instead onto block
$a\ne b$ and choosing $r$ with $c_{a,r}\ne c_{b,r}$ gives
$(\lambda_r(h)-c_{a,r})E_av(h)=hE_aH_rv(h)$. Here
$\lambda_r(h)\to c_{b,r}$, and
$E_aH_rv(h)\to(H_r)_{ab}v=(c_{a,r}-c_{b,r})\eta_{ab}v$ by \eqref{eq:off}.
Therefore
\[
 E_a v(h)=-h\eta_{ab}v+o(h),
\]
which is (ii). Finally (iii) follows from (ii) and $\|v(h)\|=1$.
\end{proof}

\begin{lemma}\label{lem:reflect}
In the situation of Lemma~\ref{lem:adapted} fix $k$, write $b=b(k)$ and
$v(h)=v_k(h)$, and put
\[
 q(h)=\frac{E_bv(h)}{\|E_bv(h)\|},\qquad
 W(h)=(I-2q(h)q(h)^*)(I-2v(h)v(h)^*).
\]
\begin{enumerate}
\item[\textup{(i)}] $W(h)=I+hK+o(h)$, where $K=K^{(k)}$ is the
skew-Hermitian matrix whose only possibly nonzero entries, in the basis
$(e_i)$, are
\[
 K_{jk}=\frac{2\ii y_jy_k L_{jk}}{\bar\Delta},\qquad
 K_{kj}=-\overline{K_{jk}},\qquad \Delta=t_j-t_k ,\qquad b(j)\ne b .
\]
\item[\textup{(ii)}] For $0\le\theta\le\pi$ let
$W_\theta(h)=e^{-\ii\theta q(h)q(h)^*}e^{\ii\theta v(h)v(h)^*}$, so that
$W_\pi(h)=W(h)$. Then
$\re d\bigl(W_\theta(h)SW_\theta(h)^*\bigr)=\re d(S)$ for all $\theta$, and
$W_\theta(h)\to I$ uniformly in $\theta$ as $h\to0$.
\end{enumerate}
\end{lemma}
\begin{proof}
(i) Write $v(h)=\alpha q+w$ with $\alpha=\|E_bv(h)\|$, $q=q(h)$ and
$w=\sum_{a\ne b}E_av(h)$, so that $w\perp q$ and $q^*v(h)=\alpha$.
Multiplying out,
\[
 W(h)=I+2\alpha\,(qw^*-wq^*)+2(\alpha^2-1)\,qq^*-2ww^* .
\]
By Lemma~\ref{lem:adapted}, $w=-h\sum_{a\ne b}\eta_{ab}e_k+o(h)$,
$\alpha=1-O(h^2)$ and $q\to e_k$. Hence $W(h)=I+hK+o(h)$ with
\[
 K=2\sum_{a\ne b}\bigl(\eta_{ab}e_k\,e_k^*-e_k\,(\eta_{ab}e_k)^*\bigr),
\]
and the entries of this matrix are the ones stated. Only the components of
$v(h)$ outside the block of $e_k$ enter at first order. The reflection in
$q(h)$ removes the motion of $v(h)$ inside that block, about which we know
nothing; in particular no differentiability of $h\mapsto v(h)$ is needed.

(ii) The vector $q(h)$ lies in an eigenspace of $T$, so
$e^{-\ii\theta qq^*}$ commutes with $T$ and
\[
 \det\bigl(W_\theta SW_\theta^*+T\bigr)
   =\det\bigl(e^{\ii\theta vv^*}Se^{-\ii\theta vv^*}+T\bigr).
\]
The projection $v(h)v(h)^*$ commutes with $A_r(1/h)$ for $r=0,1,2$, so by
Lemma~\ref{lem:phase} the real part of $\omega$ times the right side
equals $\re d(S)$. Finally $q(h)-v(h)\to0$ and
$e^{-\ii\theta e_ke_k^*}e^{\ii\theta e_ke_k^*}=I$, which gives the uniform
convergence.
\end{proof}

\begin{lemma}\label{lem:speed}
In the situation of Lemma~\ref{lem:reflect}, let $\dot R=-R[K,S]R$ be the
coefficient of $h$ in the expansion of
$\bigl(W(h)SW(h)^*+T\bigr)^{-1}$. For $j$ with $b(j)\ne b(k)$ put
\[
 A=\frac{t_k-\bar t_j}{\Delta},\qquad
 C=\frac{\bar d}{d}\frac{\bar\Delta}{\Delta},\qquad
 Z_k=1+2\ii y_k\overline{R_{kk}},\qquad \Delta=t_j-t_k .
\]
Then
\begin{equation}\label{eq:rigid-speed}
 \dot R_{jj}=-2 y_k \bar d |R_{jk}|^2(A-CZ_k).
\end{equation}
The same formula holds, for the same $k$, if $e_j$ is replaced by any unit
vector of a block different from $b(k)$.
\end{lemma}
\begin{proof}
Put $J=[K,T]$. Stationarity gives
$\overline{L_{kj}}=-(\Delta/\bar\Delta)L_{jk}$.
Thus $J$ has entries
$J_{jk}=2\ii y_jy_k\overline{L_{kj}}$ and
$J_{kj}=2\ii y_jy_k\overline{L_{jk}}$ for $b(j)\ne b(k)$, and no
others. Since $S+T=R^{-1}$, we have $[K,S]=[K,R^{-1}]-J$ and therefore
$\dot R=-R[K,S]R=[K,R]+RJR$, with
$[K,R]_{jj}=-4\ii y_j y_k\bar d |R_{jk}|^2/\Delta$. For the second
term we use the identity
\begin{equation}\label{eq:RYR}
 R^*YR=RYR^*=(R^*-R)/(2\ii),
\end{equation}
which follows from $R^{-1}-(R^*)^{-1}=2\ii Y$, and the fact that the block
of $R$ that contains $e_k$ is diagonal.
Summing over all indices except $k$ gives
\begin{align*}
 (RJR)_{jj}
 &=2\ii y_k\bar d\big[
 R_{kj}\big((RYR^*)_{jk}-y_kR_{jk}\overline{R_{kk}}\big)\\
 &\hspace{78pt}+
 R_{jk}\big((R^*YR)_{kj}-y_k\overline{R_{kk}}R_{kj}\big)\big]\\
 &=2y_k\bar d\big(|R_{jk}|^2-R_{jk}R_{kj} Z_k\big).
\end{align*}
Substituting $R_{kj}=-C\overline{R_{jk}}$ and using
$2\ii y_j/\Delta-1=A$ proves
\eqref{eq:rigid-speed}. For this fixed $k$ the calculation is
unchanged if we take for $j$ any unit vector
in a different block $a$. Indeed we may rotate the basis of that
block before computing the entries of $K$, and the diagonal form of
$R_{aa}$ was not used.
\end{proof}

\begin{prop}\label{prop:drift}
At any nonsingular stationary point in the setting of this section,
the variations of Lemma~\ref{lem:reflect} satisfy
\begin{equation}\label{eq:drift}
 d(W(h)SW(h)^*)-d(S)
  =-4\ii h y_k\sum_{j:\,b(j)\ne b(k)} y_j|L_{jk}|^2+o(h).
\end{equation}
If all $y_j$ have the same strict sign and $[S,T]\ne0$, every
neighborhood of $S$ contains points on the same support level whose
weighted determinants fill a nondegenerate segment downward from
$d(S)$ along the vertical line. Here $S$ need not be a local maximizer.
\end{prop}
\begin{proof}
Let $J=[K,T]$, with entries as in the proof of
Lemma~\ref{lem:speed}. Since $[S+T,L]=0$, the coefficient of $h$ in
the left side of \eqref{eq:drift} is
\[
 \tr L[K,S]=-\tr LJ
     =-4\ii y_k\sum_{j:\,b(j)\ne b(k)} y_j|L_{jk}|^2,
\]
where $|L_{kj}|=|L_{jk}|$ across different blocks. This proves
\eqref{eq:drift}. If $[S,T]\ne0$, then $L$ has a nonzero off-block
entry: otherwise $R=L/d$ and hence $R^{-1}=S+T$ commute with $T$.
Choose $k$ with such an entry in its column. When the $y_j$ have
the same sign, the real coefficient of $-\ii h$ is positive. Along
the sequence $h\downarrow0$ the imaginary part at the reflected
point is therefore strictly smaller. The support-preserving paths
of Lemma~\ref{lem:reflect}(ii) converge uniformly to the identity
and their determinant images contain the claimed segments.
\end{proof}

We now prove Theorem~\ref{th:rigid} in the remaining case, allowing both
signs among the $y_j$. Suppose, to the contrary, that some neighborhood of
$S$ contains no segment of the kind described in that theorem.
Shrink it to an
open neighborhood $\mathcal N$ on which $\re d\le\re d(S)$. Let
$\mathcal M$ be the path component of $S$ in the part of the level
contained in $\mathcal N$. If $\im d$ took two different values on
$\mathcal M$, it would take all intermediate values along a path in
$\mathcal M$, and the level would contain a segment of the excluded kind.
Hence $d$ is constant on
$\mathcal M$, and every point of $\mathcal M$ is a local maximizer, since
$\mathcal N$ is open and $\re d\le\re d(S)$ on $\mathcal N$.
In particular, every point of $\mathcal M$ is stationary.
Write $d$ for this common value. Lemmas~\ref{lem:adapted},
\ref{lem:reflect} and~\ref{lem:speed} apply at every point of
$\mathcal M$, and we use $S$ also for an arbitrary
point of $\mathcal M$. By Lemma~\ref{lem:reflect}(ii), for small $h$
in the sequence the path $\theta\mapsto W_\theta(h)SW_\theta(h)^*$ stays in
$\mathcal N$ and on the level. Hence
\begin{equation}\label{eq:inM}
   W(h)SW(h)^*\in\mathcal M \qquad\text{for all small $h$ in the sequence.}
\end{equation}

\begin{lemma}\label{lem:balance}
Under the assumption just made, at every point of $\mathcal M$ and for
every adapted basis as in Lemma~\ref{lem:adapted},
\begin{equation}\label{eq:rigid-balance}
 \sum_{j:\,b(j)\ne b(k)}y_j|L_{jk}|^2=0\qquad(1\le k\le n).
\end{equation}
Consequently $\im R_{kk}=-y_k|R_{kk}|^2$, that is, $|Z_k|=1$, and each
matrix $I+2\ii y_aR_{aa}^*$ is unitary at every point of $\mathcal M$.
\end{lemma}
\begin{proof}

By \eqref{eq:inM}, the left side of \eqref{eq:drift} vanishes.
Since $y_k\ne0$, dividing by $h$ and passing to the limit gives
\eqref{eq:rigid-balance}.
Doing this for each $k$ and using the $(k,k)$ entry of
\eqref{eq:RYR}
gives $\im R_{kk}=-y_k|R_{kk}|^2$. Equivalently
$Z_k=1+2\ii y_k\overline{R_{kk}}$ has modulus one. In invariant
terms, at every point of $\mathcal M$ each matrix
\[
                    I+2\ii y_a R_{aa}^*
\]
is unitary: in the adapted basis it is diagonal with entries $Z_k$.
\end{proof}

\begin{lemma}\label{lem:finite}
Under the same assumption, let $a\ne b$ be blocks with $y_ay_b>0$. There
is a finite set $\Phi=\Phi(d,t_a,t_b)\subset\C$ with the following
property. At every point of $\mathcal M$ and for every adapted basis as in
Lemma~\ref{lem:adapted}, if $e_j$ lies in block $a$, $e_k$ lies in block
$b$ and $R_{jk}\ne0$, then $R_{jj}\in\Phi$.
\end{lemma}
\begin{proof}
Call such indices $j,k$ \emph{linked}. Let $A$ and $C$ be as in
Lemma~\ref{lem:speed} and put $B=(\bar t_k-t_j)/\Delta$. Then
\[
 |A|=|B|=r>1,\qquad r^2=1+\frac{4y_j y_k}{|\Delta|^2},
 \qquad AB=r^2\frac{\bar\Delta}{\Delta}.
\]
In particular \eqref{eq:rigid-speed} is nonzero, because $|CZ_k|=1$
by Lemma~\ref{lem:balance}. At the initial
diagonal block the first variation of its unitarity identity gives
$\im(Z_j\dot R_{jj})=0$. Indeed, the points $W(h)SW(h)^*$ lie in
$\mathcal M$ by \eqref{eq:inM}, so the matrix
$U(h)=I+2\ii y_aR_{aa}(h)^*$ formed at these points is unitary. The
coefficient of $h$ in $U(h)U(h)^*=I$ is $\dot UU^*+U\dot U^*=0$ with
$\dot U=2\ii y_a\dot R_{aa}^*$, and its $(j,j)$ entry equals
$4y_a\im(Z_j\dot R_{jj})$. Applying this to the reflection based at
$k$ and then interchanging $j,k$ yields
\[
 \im(\bar d A Z_j)=\im(\bar d B Z_k)=\im(\bar d C Z_j Z_k).
\]
Write $d=|d|e^{\ii\psi}$,
$e^{-\ii\psi}A Z_j=r e^{\ii\alpha}$ and
$e^{-\ii\psi}B Z_k=r e^{\ii\beta}$. Then
\[
 r\sin\alpha=r\sin\beta=\sin(\alpha+\beta-\psi).
\]
Modulo $2\pi$, either $\beta=\alpha$ or $\beta=\pi-\alpha$.
In the two cases the equations become
$r\sin\alpha=\sin(2\alpha-\psi)$ and $r\sin\alpha=\sin\psi$,
respectively. Neither equation is an identity in $\alpha$: the first
has a nonzero second harmonic, and the second has a nonzero first
harmonic. Each has only finitely many solutions modulo $2\pi$.
Thus the possible values of $Z_j$, and hence of $R_{jj}$, for linked indices in these
two blocks belong to a finite set depending only on $d,t_a,t_b$.
\end{proof}

\emph{End of the proof of Theorem~\ref{th:rigid}.}
If $[S,T]\ne0$, then $R$ has a nonzero off-block entry. By
\eqref{eq:rigid-balance} some such pair satisfies $y_j y_k>0$.
Fix the two corresponding blocks $a,b$, and let $\Phi$ be the finite
set of Lemma~\ref{lem:finite}.

If the blocks were one-dimensional, the nonzero entry $R_{jk}$
would stay nonzero under the reflection for small $h$. Finiteness
would force $R_{jj}$ to stay fixed, contradicting
\eqref{eq:rigid-speed}. To handle multiplicities write
$D=R_{aa}$ and $F=R_{ab}$. The finite set just found gives a
polynomial $p$ with simple roots such that
\[
                         p(D)F=0
\]
throughout $\mathcal M$. Indeed in an adapted basis each row of
$F$ is zero or the associated eigenvalue of $D$ is a root.
Adjoin to the roots of $p$ any missing eigenvalues of $D$ at the
initial point, so that $p(D)=0$ there.

Choose a spectral projection $P$ of the initial $D$ for an
eigenvalue $\lambda$ and a vector $e_k$ of the initial adapted basis in block $b$ such
that $w=PFe_k\ne0$. Take the reflection based at $k$. Expanding
$p(D)F=0$ to first order and multiplying by $P$ gives
\[
                   p'(\lambda)P\dot D P F=0 .
\]
Here we used the formula for the derivative of a polynomial of a
normal matrix. If $D$ has spectral projections $P_\mu$, the derivative of
$p(D)$ in the direction $\dot D$ is
$\sum_{\mu,\nu}p[\mu,\nu]\,P_\mu\dot DP_\nu$, where
$p[\mu,\nu]=(p(\mu)-p(\nu))/(\mu-\nu)$ for $\mu\ne\nu$ and
$p[\mu,\mu]=p'(\mu)$. Since $p$ vanishes on the spectrum of the initial
$D$, only the terms with $\mu=\nu$ remain. Since $p'(\lambda)\ne0$, applying the compressed equation to $e_k$
gives $P\dot D w=0$ and hence $w^*\dot D w=0$. But if the vector
$e_j$ in Lemma~\ref{lem:speed} is chosen as $w/\|w\|$, then
$|e_j^*Re_k|=\|w\|>0$ because $w=PFe_k$. Equation
\eqref{eq:rigid-speed} gives $e_j^*\dot D e_j\ne0$, since $|A|>1$
and $|CZ_k|=1$. This is the desired contradiction, and
Theorem~\ref{th:rigid} is proved.\qed

\subsection{The singular case and a second proof of the main theorem}

The next lemma will be used only in the singular case. It avoids
any assumption about the geometry of the entire determinant range.

\begin{lemma}\label{lem:zero-sector}
Let $S$ be Hermitian and $T$ diagonal with no real eigenvalues.
Suppose $\det(S+T)=0$. Then in no neighborhood of $S$ on its
unitary orbit are all determinant values $\det(S'+T)$ contained
in a closed sector of aperture less than $\pi$ with vertex zero.
\end{lemma}
\begin{proof}
Assume there is such an open neighborhood. Among the singular
matrices $S'+T$ with $S'$ in the neighborhood, choose one of
least nullity $m$ and denote its Hermitian summand again by $S$.
Put $M=S+T$, $X=\ker M^*$ and $Y_0=\ker M$. Since
$M-M^*=T-T^*$ is invertible, $X\cap Y_0=\{0\}$. In particular
$X\ne Y_0$, and both spaces have dimension $m$.

For a skew-Hermitian matrix $K$, put
$M(\tau)=e^{\tau K}Se^{-\tau K}+T$. Choose a unitary matrix $F$
sending $X$ onto $Y_0$. Relative to $X\oplus X^\perp$,
$MF=0\oplus N$ with $N$ invertible. For small $\tau$, the Schur
complement of the lower diagonal block of $M(\tau)F$ equals
\[
 \tau P_X[K,S]F|_X+O(\tau^2),
\]
where $P_X$ denotes orthogonal projection onto $X$. If $m=1$,
the determinant derivative along any such curve is zero,
because both signs of $\tau$ must give values in the same
sector. The determinant of the lower diagonal block has a nonzero limit,
so the Schur complement formula gives
\begin{equation}\label{eq:zero-tangent}
                  x^*[K,S]y=0
             \qquad (x\in X,\ y\in Y_0).
\end{equation}
Every complex matrix is a complex linear combination of
skew-Hermitian matrices, so this equality holds for every $K$.
By the nondegenerate trace pairing,
$\tr([S,yx^*]K)=0$ for every $K$ implies $[S,yx^*]=0$.
For nonzero $x$, $y$, it follows that the range of $yx^*$, namely
$\C y$, is invariant under $S$.

Suppose $m\ge2$. For any unit vector $v\in Y_0^\perp$ take
$K=\ii vv^*$ and $W=e^{\tau K}$. Since $W^*y=y$ for every
$y\in Y_0$,
\[
       (WSW^*+T)y=(W-I)Sy .
\]
The restriction of $WSW^*+T$ to $Y_0$ has rank at most one,
so the matrix stays singular. For small $\tau$ it must have
nullity at least $m$ by our choice of $S$. Since the lower block remains invertible, the nullity equals the
nullity of the Schur complement of order $m$. The latter must
therefore be zero as a matrix for all sufficiently small $\tau$.
Its first derivative gives \eqref{eq:zero-tangent} for this $K$, or
\[
                  (x^*v)(v^*Sy)=0
                \qquad (x\in X,\ y\in Y_0).
\]
By homogeneity the identity holds for all $v\in Y_0^\perp$.
Those with nonzero projection onto $X$ are dense in
$Y_0^\perp$, since $X\ne Y_0$ and the two spaces have the same
dimension. Hence $SY_0\subseteq Y_0$.

In either case $Y_0$ contains an eigenvector $y$ of $S$.
If $Sy=ay$, then $a\in\R$ and $Ty=-ay$ because $My=0$.
This contradicts the assumption on the eigenvalues of $T$.
\end{proof}

\subsubsection*{Second proof of Theorem~\ref{th:main}}

This proof uses Corollary~\ref{cor:rigid} and
Lemma~\ref{lem:zero-sector}, but not Lemma~\ref{reflection}.
Let $T$ have no real
eigenvalues and write $\mathcal D$ for the set of $\det(S+T)$ as
$S$ varies over the Hermitian orbit. Consider the support function
\[
               h_{\mathcal D}(\theta)=\max_{z\in\mathcal D}\re(e^{\ii\theta}z).
\]
This function is Lipschitz. At every point of differentiability
and for each maximizing $z$,
\[
                e^{\ii\theta}z=h_{\mathcal D}(\theta)-\ii h_{\mathcal D}'(\theta).
\]
Indeed the difference between $h_{\mathcal D}$ and the function defined by this
fixed $z$ has a minimum there. Thus the maximizing value is unique.
Whenever it is nonzero, Corollary~\ref{cor:rigid} shows that it is a
permutation product.

If the inclusion failed, the strict support gap would persist on an
open interval. The preceding argument forces $h_{\mathcal D}$ to vanish at each
differentiability point of this interval, hence everywhere on it.
At any differentiability point of the interval, the unique
maximizing value is zero, so $0\in\mathcal D$. Choose two
directions from the interval with arguments differing by a number
strictly between $0$ and $\pi$. Since the support function vanishes
in both directions, $\mathcal D$ is contained in the intersection
of the two corresponding closed half-planes through zero.
This is a sector of aperture less than $\pi$, contrary to
Lemma~\ref{lem:zero-sector} applied at a matrix realizing zero.
Continuity removes the restriction on $T$, and Lemma~\ref{lem:mobius}
finishes the proof.

\section{Extremal and near-extremal bases}\label{sec:extremal}

The following argument separates the convex inclusion from the
geometry of its equality cases. Throughout this section $n\ge3$,
$s\in\C^n$ has at least two distinct entries, $t\in\C^n$,
$T=\diag(t)$, and $S=V\diag(s)V^*$ with $V\in\U(n)$.
Except in Lemma~\ref{lem:generic}, we assume that for some
open neighborhood $\mathcal O$ of $t$,
\begin{equation}\tag{L}\label{eq:local-inclusion}
 \det(V\diag(s)V^*+\diag(t'))\in
       \conv\left\{\prod_i(s_{\pi(i)}+t'_i):\pi\in S_n\right\}
       \qquad (t'\in\mathcal O,\ V\in\U(n)).
\end{equation}
Theorem~\ref{th:main} supplies (L) with $\mathcal O=\C^n$ whenever
$s$ lies on a generalized circle. In this section the first
list need not lie on a generalized circle if (L) is known by
other means. No simplicity assumption is placed on either list.
\begin{definition}\label{def:assign}
An \emph{assignment} is a vector $p=(p_1,\ldots,p_n)$ that is a
rearrangement of the list $s$. Its \emph{product} is
\[
     P_p(t)=\prod_{j=1}^n(p_j+t_j).
\]
The products of the assignments are the permutation products, so their
convex hull is the permutation polygon. When $s$ has repeated entries,
several permutations give the same assignment; we count assignments, not
permutations. Two assignments $p,q$ form an \emph{exchange at the
positions $j\ne k$} if they differ exactly in these two positions, so that
$p_j=q_k\ne p_k=q_j$. An edge of the polygon whose endpoints are the
products of an exchange is an \emph{exchange edge}. We say that $t$
satisfies \emph{condition}~\textup{(H)} if the permutation polygon has
nonempty interior and each of its edges contains the products of exactly
two assignments, namely those at its endpoints.
\end{definition}

Condition (H) allows products in the interior of the polygon to coincide
or to vanish. It is generic in the following sense.

\begin{lemma}\label{lem:generic}
For fixed $s$, condition \textup{(H)} is open, and it holds for all $t$ in
an open dense subset of $\C^n$.
\end{lemma}
\begin{proof}
The products $P_p$ of distinct assignments are distinct polynomials in
$t$, because they have different linear factors. We claim that no three
of them are collinear for all $t$ in an open set. Otherwise, for three
assignments $p,q,w$, the ratio $(P_q-P_p)/(P_w-P_p)$ would be real on an
open set, hence equal to a constant $\lambda\in\R$ there. Comparing the
coefficients of $\prod_{\ell\ne j}t_\ell$ for all $j$ gives
$q-p=\lambda(w-p)$ in $\C^n$, so the three distinct vectors $p,q,w$ lie on
a real line. This is impossible, because they have the same Euclidean
norm. Hence the set of $t$ for which the products are pairwise distinct
and no three of them are collinear is the complement of finitely many
proper real algebraic subsets of $\C^n$; it is open and dense. On this set
(H) holds: there are at least three assignments, since $n\ge3$ and $s$ is
not constant, so the polygon has interior, and a third product on an edge
would be collinear with its endpoints. Finally (H) is an open condition,
because under a small change of $t$ the products at the vertices still
form a convex circuit and every other product stays strictly on the inner
side of each edge line.
\end{proof}

\begin{prop}[Extremal bases]\label{prop:extremal}
Let $t$ satisfy \textup{(H)}, let $\omega$ be a direction, and suppose
that $S=V\diag(s)V^*$ maximizes $\re\bigl(\omega\det(S+T)\bigr)$ over
$V\in\U(n)$. Then there are an edge $[P_p,P_q]$ of the permutation polygon
and a number $\gamma\in[0,1]$ such that
\begin{equation}\label{eq:edge-identity}
 \det\bigl(S+\diag(t')\bigr)=(1-\gamma)P_p(t')+\gamma P_q(t')
              \qquad\text{for all }t'\in\C^n .
\end{equation}
Moreover:
\begin{enumerate}
\item[\textup{(a)}] If $\gamma=0$ or $\gamma=1$, then $S=\diag(p)$ or
$S=\diag(q)$, respectively. In particular $S$ commutes with $T$.
\item[\textup{(b)}] If $0<\gamma<1$, then $p,q$ form an exchange at two
positions $j,k$, the products $P_p,P_q$ are both extreme in the direction
$\omega$, and $S$ is the direct sum of $\diag(p_i)_{i\ne j,k}$ and of a
normal $2\times2$ block on the positions $j,k$, with eigenvalues $p_j,p_k$
and diagonal entries $(1-\gamma)p_j+\gamma p_k$ and
$\gamma p_j+(1-\gamma)p_k$.
\end{enumerate}
Conversely, if $p,q$ form an exchange at $j,k$, then for every
$\gamma\in[0,1]$ a rotation of $\diag(p)$ in the coordinate plane of
$e_j,e_k$ gives a matrix $S$ in the orbit that satisfies
\eqref{eq:edge-identity}.
\end{prop}
\begin{proof}
Let $D=\det(S+T)$. By (L) the range is contained in the
permutation polygon, and the vertices of the polygon belong to the range.
Hence $D$ maximizes $\re(\omega z)$ over the polygon and lies on its
boundary. Choose an edge $[P_p,P_q]$ that contains $D$, one of the two
edges at $D$ if $D$ is a vertex, and write $D=(1-\gamma)P_p+\gamma P_q$
with $0\le\gamma\le1$.

By (H) every product other than $P_p,P_q$ lies strictly on one side of the
line through this edge, and this persists for $t'$ near $t$. By
(L), the number
$\det(S+\diag(t'))$ lies in the polygon of $t'$. Therefore the function
\[
  \Psi(t')=\frac{\det(S+\diag(t'))-P_p(t')}{P_q(t')-P_p(t')},
\]
which is holomorphic near $t$, has an imaginary part of constant sign
there. Since $\Psi(t)=\gamma$ is real, the maximum principle shows that
$\Psi$ is constant. This gives \eqref{eq:edge-identity} near $t$ and then,
both sides being polynomials, for all $t'$.

Put $\Delta_i=q_i-p_i$ and $c=\gamma(1-\gamma)$. Comparing in
\eqref{eq:edge-identity} the coefficients of $\prod_{\ell\ne i}t'_\ell$ and
of $\prod_{\ell\ne i,l}t'_\ell$ gives
\begin{equation}\label{eq:edge-coeff}
 S_{ii}=(1-\gamma)p_i+\gamma q_i,\qquad
             -S_{il}S_{li}=c\,\Delta_i\Delta_l\quad (i\ne l).
\end{equation}
Normality now enters through the identity
$\|S\|_F^2=\sum_i|p_i|^2=\sum_i|q_i|^2$. Subtracting the sum of the
squared moduli of the diagonal entries in \eqref{eq:edge-coeff}
from this identity gives
\begin{equation}\label{eq:edge-energy}
   \sum_{i\ne l}|S_{il}|^2=c\sum_i|\Delta_i|^2 .
\end{equation}
If $c=0$, then $S$ is diagonal and \eqref{eq:edge-coeff} gives (a).

Let $c>0$. By \eqref{eq:edge-coeff} and the inequality between the
arithmetic and the geometric mean,
\[
 \sum_{i\ne l}|S_{il}|^2\ge\sum_{i\ne l}|S_{il}S_{li}|
   =c\Bigl(\bigl(\textstyle\sum_i|\Delta_i|\bigr)^2-\sum_i|\Delta_i|^2\Bigr),
\]
so that \eqref{eq:edge-energy} gives
$(\sum_i|\Delta_i|)^2\le2\sum_i|\Delta_i|^2$. On the other hand
$\sum_i\Delta_i=0$, so each $|\Delta_i|$ is at most half of
$\sum_i|\Delta_i|$, and therefore
$2\sum_i|\Delta_i|^2\le(\sum_i|\Delta_i|)^2$. Equality holds throughout. In particular every nonzero
$|\Delta_i|$ equals half of $\sum_l|\Delta_l|$, so exactly two
of the $\Delta_i$ are nonzero, at positions $j,k$. Since $p$ and $q$
are rearrangements of the same list, they form an exchange at those
positions. Equality in the arithmetic--geometric mean inequality
gives $|S_{il}|=|S_{li}|$ for all $i\ne l$. By \eqref{eq:edge-coeff},
these entries vanish unless $\{i,l\}=\{j,k\}$. Thus $S$ is the direct sum
described in (b). The $2\times2$ block is normal because $S$ is, and its
eigenvalues are $p_j,p_k$ because the remaining eigenvalues of $S$ are the
$p_i$ with $i\ne j,k$. Since $D$ lies in the open segment between $P_p$
and $P_q$ and maximizes $\re(\omega z)$ over the polygon, both endpoints
are extreme in the direction $\omega$.

For the converse, let $W$ be a unitary matrix that acts on the plane of
$e_j,e_k$ and fixes the other basis vectors, and put $\alpha=|W_{jk}|^2$.
Expanding the $2\times2$ determinant on the positions $j,k$ gives
\[
 \det\bigl(W\diag(p)W^*+\diag(t')\bigr)=(1-\alpha)P_p(t')+\alpha P_q(t'),
\]
and $\alpha$ takes every value in $[0,1]$.
\end{proof}

\begin{cor}\label{cor:boundary}
Let $t$ satisfy \textup{(H)}.
\begin{enumerate}
\item[\textup{(a)}] The range $\{\det(V\diag(s)V^*+T):V\in\U(n)\}$ meets
the boundary of the permutation polygon exactly in the vertices and in the
exchange edges, and it contains every exchange edge.
\item[\textup{(b)}] If some edge of the polygon is not an exchange edge,
the range is not convex.
\item[\textup{(c)}] Every maximizing basis in a direction $\omega$ has
the form $V=WV_0$, where $V_0\diag(s)V_0^*=\diag(p)$ for an assignment $p$
whose product is extreme in the direction $\omega$, and $W$ is either the
identity or a unitary matrix acting on the coordinate plane of an exchange
$p,q$ whose two products are extreme in the direction $\omega$.
\end{enumerate}
\end{cor}
\begin{proof}
A point of the range on the boundary of the polygon is extreme in some
direction, so Proposition~\ref{prop:extremal} applies to it; this gives
(a) and (c). In (b), the endpoints of the edge belong to the range but its
other points do not.
\end{proof}

For $n=3$ and distinct eigenvalues, two different permutations
are related by a transposition precisely when they have different
parities. Under (H), part (a) therefore recovers the boundary
obstruction underlying the order-three convexity criterion in
\cite[Theorem~3.3]{bpp88}. That criterion, together with the
star-shapedness in order three, gives convexity when adjacent
vertices alternate between the two parity classes. We do not
assert that attainment of the entire boundary is sufficient for
convexity in arbitrary dimension. Proposition~\ref{prop:extremal}
also identifies the bases giving the boundary values, which is the
property we will quantify below.

If the polygon has a vertex $P_p$ and $\omega$ is a direction
in which $P_p$ is the only extreme point of the polygon, then the
maximizers are exactly the matrices $S=\diag(p)$. This is the counterpart,
for generic $t$, of Corollary~\ref{cor:rigid}; here it is deduced from
(L) and not from the rigidity theorem.

\subsection{A stability estimate}\label{sec:stability}
We now quantify Proposition~\ref{prop:extremal}: if the determinant is
close to an edge of the polygon, the basis is close to the extremal bases
of that edge. For this we normalize $\|s\|_\infty\le1$ and
$\|t\|_\infty\le1$, and we assume (H). Orient the boundary of the
permutation polygon counterclockwise. For an oriented edge from $P_p$ to
$P_q$ put
\[
 Q_{pq}(z)=\im\big((z-P_p)\overline{(P_q-P_p)}\big),
\]
which is nonnegative on the polygon and vanishes on the line through the
edge. Let
\[
 \eta=\min_{s_i\ne s_j}|s_i-s_j|,\qquad
 \Gamma=\min_{(p,q),\ w\ne p,q}Q_{pq}(P_w),
\]
where $(p,q)$ ranges over the oriented edges and $w$ over the remaining
assignments. Both numbers are positive by the assumptions on $s$ and (H). Fix $r$ with
\begin{equation}\label{eq:r-choice}
 0<r\le\tfrac12,\qquad 2Kr\le\Gamma,\qquad\text{where}\quad
 \Lambda=2+2r,\quad K=16n\Lambda^{2n-1},
\end{equation}
Require also $\{t+z:\|z\|_\infty\le r\}\subseteq\mathcal O$,
and put $E=6\Lambda^n(2/r)^{n-1}$. Such an $r$ exists because
$\mathcal O$ is open and $K\le16n\,3^{2n-1}$. When $s$ lies on a
generalized circle only \eqref{eq:r-choice} is needed.

\begin{theorem}[Stability near an edge]\label{th:stability}
With these assumptions and notation, let $V\in\U(n)$, $S=V\diag(s)V^*$
and $D_V=\det(S+T)$. Let $(p,q)$ be an oriented edge, and define $y\ge0$
and $u$ by
\[
     Q_{pq}(D_V)=y\,|P_q-P_p|^2,\qquad u=Ey .
\]
Put $\Delta_i=q_i-p_i$ and
\[
 \gamma=\re\left(\frac{D_V-P_p}{P_q-P_p}\right).
\]
Then the following hold.
\begin{enumerate}
\item[\textup{(a)}] If $u\le1$,
\begin{equation}\label{eq:minorerror}
 |S_{ii}-p_i-\gamma\Delta_i|\le u,\qquad
 |S_{il}S_{li}+\gamma(1-\gamma)\Delta_i\Delta_l|\le6u\quad(i\ne l).
\end{equation}
\item[\textup{(b)}] If $p$ and $q$ differ in at least three positions,
then for $w=p$ or for $w=q$
\begin{equation}\label{eq:monomialedge}
   \sum_{i}\ \sum_{\ell:\ s_\ell\ne w_i}|V_{i\ell}|^2
                          \le\frac{48n^2u}{\eta^3}.
\end{equation}
\item[\textup{(c)}] If $p$ and $q$ form an exchange at the positions
$j,k$, then
\begin{equation}\label{eq:monomialexchange}
   \sum_{i\ne j,k}\ \sum_{\ell:\ s_\ell\ne p_i}|V_{i\ell}|^2
                          \le\frac{48n^2u}{\eta^3}.
\end{equation}
\end{enumerate}
\end{theorem}

The number $y$ is the distance to the line through the edge divided
by its length. By (L), $y\ge0$. The sums in
\eqref{eq:monomialedge} and \eqref{eq:monomialexchange} measure the
mass of entries of $V$ outside the allowable eigenspaces. They
vanish exactly at the configurations in
Proposition~\ref{prop:extremal} corresponding to the selected edge.
\begin{proof}
For $z\in\C^n$ let $P_w(z)$, $D_V(z)$ and $Q^z_{pq}$ denote the quantities
obtained when $t$ is replaced by $t+z$.

\emph{Persistence of the edges.} Let $\|z\|_\infty\le r$. Every factor
$w_i+t_i+z_i$ of a product $P_w(z)$ has modulus at most $\Lambda$ and differs from $w_i+t_i$ by
at most $r$, so telescoping the products gives
$|P_w(z)-P_w|\le n\Lambda^{n-1}r$. Expanding the difference of two
products of differences we get
\begin{equation}\label{eq:arealip}
 \big|Q^z_{pq}(P_w(z))-Q_{pq}(P_w)\big|\le Kr\le\Gamma/2 .
\end{equation}
Hence $Q^z_{pq}(P_w(z))>0$ for every oriented edge $(p,q)$ and every other
assignment $w$. The oriented edges therefore persist: they form a closed
convex circuit with all other products strictly to its left, and this
circuit is the boundary of the polygon of $t+z$. In particular
$P_q(z)\ne P_p(z)$.

\emph{Holomorphic estimate.} Fix the edge $(p,q)$ and $V$. By the preceding estimate and (L), the holomorphic function
\[
         f(z)=\frac{D_V(z)-P_p(z)}{P_q(z)-P_p(z)}
\]
maps the polydisc $\|z\|_\infty<r$ into the closed upper half-plane.
Write $f(0)=\gamma+\ii y$ with $\gamma$ real; this $y$ is the number in
the statement. We claim that $|f(z)-\gamma|\le3y$ for
$\|z\|_\infty\le r/2$. If $y=0$, the maximum principle shows that $f$ is
constant. If $y>0$, then $\im f>0$ on the polydisc, and Schwarz's lemma on
each complex line through zero, applied to
$g=(f-f(0))/(f-\overline{f(0)})$, gives $|g(z)|\le\frac12$; since
$f-f(0)=2\ii y\,g/(1-g)$, we get $|f(z)-f(0)|\le2y$. It follows that
\[
 \left|D_V(z)-(1-\gamma)P_p(z)-\gamma P_q(z)\right|
       \le 6\Lambda^n y \qquad(\|z\|_\infty\le r/2).
\]
By Cauchy's estimate on the polydisc of radius $r/2$, every coefficient of
degree $n-1$ or $n-2$ of this polynomial in $z$ has modulus at most
$6\Lambda^ny(2/r)^{n-1}=u$.

\emph{Coefficient estimates.} The coefficient of
$\prod_{\ell\ne i}z_\ell$ in $D_V(z)$ is $S_{ii}+t_i$, and in
$(1-\gamma)P_p(z)+\gamma P_q(z)$ it is $p_i+\gamma\Delta_i+t_i$. This gives
the first inequality in \eqref{eq:minorerror}. The coefficient of
$\prod_{\ell\ne i,l}z_\ell$ is $(S_{ii}+t_i)(S_{ll}+t_l)-S_{il}S_{li}$ on
one side and
$(p_i+\gamma\Delta_i+t_i)(p_l+\gamma\Delta_l+t_l)+c\,\Delta_i\Delta_l$ on
the other, where $c=\gamma(1-\gamma)$. If $u\le1$, then
$|S_{ii}+t_i|\le2$ and $|p_i+\gamma\Delta_i+t_i|\le3$, so replacing the two
diagonal entries costs at most $5u$, and the second inequality in
\eqref{eq:minorerror} follows. This proves (a). Since
$\|S\|_F^2=\sum_i|p_i|^2=\sum_i|q_i|^2$, the first inequality also gives,
with $B=\sum_i|\Delta_i|^2$,
\begin{equation}\label{eq:energyerror}
 \Big|\sum_{i\ne l}|S_{il}|^2-cB\Big|\le3nu \qquad(u\le1).
\end{equation}
These estimates do not require $\gamma$ to lie in $[0,1]$.

\emph{Concentration in eigenspaces.} If $u>1$, then (b) and (c) are trivial,
because the left sides are at most $n$ and $\eta\le2$. Let $u\le1$, and
put $A=\sum_i|\Delta_i|$.

Suppose first that $p,q$ differ in at least three positions. From
\eqref{eq:minorerror}, the inequality between the arithmetic and the
geometric mean, and \eqref{eq:energyerror}, we obtain
\[
 |c|(A^2-B)-6n(n-1)u
      \le\sum_{i\ne l}|S_{il}|^2\le cB+3nu .
\]
As $cB\le |c|B$, this yields $|c|\,(A^2-2B)\le6n^2u$.

Let $k$ be the number of nonzero $\Delta_i$. Since $\sum_i\Delta_i=0$,
each $|\Delta_i|$ is at most $A/2$. For $\Delta_i\ne0$ we also have
$|\Delta_i|\ge\eta$. Consequently
\[
 A^2-2B
 =\sum_{\Delta_i\ne0}|\Delta_i|(A-2|\Delta_i|)
 \ge \eta(k-2)A\ge\eta A.
\]
As $B\le2A$, it follows that $|c|B\le12n^2u/\eta$. Interchanging $p$ and
$q$ and replacing $\gamma$ by $1-\gamma$ if necessary, we can assume
$|\gamma|\le|1-\gamma|$, so $\gamma^2\le|c|$. The diagonal estimate
and \eqref{eq:energyerror} now give
\[
 \sum_i\|(S-p_iI)e_i\|^2
 \le 3|c|B+3nu+2nu^2
 \le \frac{48 n^2u}{\eta},
\]
using $u\le1$, $\eta\le2$ and $n\ge3$.

Suppose next that $p,q$ form an exchange at $j,k$. By
\eqref{eq:minorerror} the two terms $|S_{jk}|^2+|S_{kj}|^2$ already
contribute at least $|c|B-12u$ to the sum in \eqref{eq:energyerror}. Thus
\[
          \sum_{i\ne j,k}\|(S-p_iI)e_i\|^2
            \le(3n+12)u+nu^2\le48n^2u/\eta .
\]
In both cases the spectral decomposition $S=V\diag(s)V^*$ gives
\[
 \|(S-p_iI)e_i\|^2=\sum_\ell|s_\ell-p_i|^2|V_{i\ell}|^2
   \ge\eta^2\sum_{\ell:\,s_\ell\ne p_i}|V_{i\ell}|^2 ,
\]
and (b), (c) follow.
\end{proof}

\begin{cor}[Distance to the extremal bases]\label{cor:distance}
Under the assumptions of Theorem~\ref{th:stability}, write
\[
 \mathcal Z_{pq}=\{W\in\U(n):
 \det(W\diag(s)W^*+T)\in[P_p,P_q]\}.
\]
Then
\begin{equation}\label{eq:distance}
 \inf_{W\in\mathcal Z_{pq}}\|V-W\|_F^2
 \le
 \begin{cases}
 96n^2 E y/\eta^3,&\text{if $p,q$ do not form an exchange},\\
 288n^2 E y/\eta^3,&\text{if $p,q$ form an exchange}.
 \end{cases}
\end{equation}
The corresponding distance between matrices on the orbit satisfies
$\inf_{W\in\mathcal Z_{pq}}\|V\diag(s)V^*-W\diag(s)W^*\|_F
\le 2\|s\|_\infty\inf_{W\in\mathcal Z_{pq}}\|V-W\|_F$.
\end{cor}
\begin{proof}
For a non-exchange edge choose the assignment $w=p$ or $w=q$
given by part (b) of Theorem~\ref{th:stability} and put $J=\varnothing$.
For an exchange at $j,k$ put $w=p$ and $J=\{j,k\}$. In either case
let
\[
     m=\sum_{i\notin J}\sum_{\ell:\,s_\ell\ne w_i}|V_{i\ell}|^2.
\]
We construct a unitary matrix $\widetilde V$ in $\mathcal Z_{pq}$
with $\|V-\widetilde V\|_F^2\le 2m$ if $J=\varnothing$, and with
$\|V-\widetilde V\|_F^2\le6m$ otherwise.

For each distinct value $\xi$ of $s$, consider the submatrix
$B_\xi$ of $V$ on the rows $i\notin J$ with $w_i=\xi$ and columns
$\ell$ with $s_\ell=\xi$. There are no more rows than columns,
and its singular values $\sigma_\nu$ lie in $[0,1]$.
Using a singular value decomposition, replace each singular
value by $1$ to obtain a matrix with orthonormal rows,
$\widetilde B_\xi$, on that same rectangle. The squared
change is $\sum_\nu(1-\sigma_\nu)^2\le\sum_\nu(1-\sigma_\nu^2)$.
Place these corrected rectangles in disjoint row and column
groups and set all other entries to zero on the rows $i\notin J$.
Denote this row matrix by $\widetilde A$ and the original rows
by $A$. Summing the singular value estimates and accounting
for the discarded entries yields
\[
       \|\widetilde A-A\|_F^2\le 2m,\qquad
       \widetilde A\widetilde A^*=I.
\]
If $J=\varnothing$, this is already the required unitary.

Otherwise write $C$ for the two original rows in $J$ and let
$P=I-\widetilde A^*\widetilde A$, the rank-two projection
onto the orthogonal complement of the corrected row space.
Since $CA^*=0$,
\[
 \|C(I-P)\|_F^2=\|C\widetilde A^*\|_F^2
             \le\|\widetilde A-A\|_F^2\le2m.
\]
Correct the two rows of $CP$ to an orthonormal basis of
the row space of $P$ by the same singular value
construction, completing within that space if a singular value
vanishes. Its squared cost, including the component discarded
by projection, is at most $2\|C(I-P)\|_F^2\le4m$.
Together the corrected rows give the desired unitary
$\widetilde V$ at squared distance at most $6m$.
The corresponding conjugate of $\diag(s)$ is diagonal on
the rows outside $J$ with entries $w_i$. In the exchange case
the remaining normal block has exactly the eigenvalues
$p_j,p_k$, so its determinant lies on the exchange edge
by Proposition~\ref{prop:extremal}. Thus in both cases
$\widetilde V\in\mathcal Z_{pq}$. Substitution of
Theorem~\ref{th:stability}(b),(c) proves \eqref{eq:distance}.
The matrix estimate follows by expanding the difference of the
two conjugates and using unitary invariance of the Frobenius norm.
\end{proof}

\begin{example}\label{ex:nonconvex}
The following data exhibit the sharp order of the distance
estimate. Take $s=(0,1,2)$ and $t=(-4-4\ii,-4+4\ii,2\ii)$. The six products are
\[
\begin{array}{c|rrrrrr}
p &(0,1,2)&(0,2,1)&(1,0,2)&(1,2,0)&(2,0,1)&(2,1,0)\\ \hline
\re P_p&64&40&48&8&8&-8\\
\im P_p&48&40&64&44&56&44
\end{array}
\]
The counterclockwise vertices of the polygon are
$64+48\ii$, $48+64\ii$, $8+56\ii$, $-8+44\ii$, $40+40\ii$.
Indeed, for each oriented consecutive pair of vertices the signed
area with any of the remaining products is strictly positive,
with minimum $64$.
Thus (H) holds. The edge from $-8+44\ii$ to $40+40\ii$ corresponds
to $(2,1,0)$ and $(0,2,1)$, which differ at all three positions.
Thus both endpoint permutations have the same parity and the
edge is not an exchange edge. Its interior is omitted from the
range, in agreement with the order-three convexity criterion
of \cite{bpp88}.
\end{example}

The exponent $1/2$ in the resulting distance bound is optimal in
general. Indeed, take the simple spectrum and the non-exchange
edge of Example~\ref{ex:nonconvex}, rescaling both lists if needed
to satisfy the normalization. Start from a permutation matrix
$V_0$ for the endpoint $p$. Rotate it in a coordinate plane
corresponding to a transposition of $p$, giving $V_\theta$ and
a third assignment $w$ distinct from $p,q$. The determinant is
$(1-\sin^2\theta)P_p+\sin^2\theta P_w$, and hence
$y=c_0\sin^2\theta$ with $c_0>0$. By
Proposition~\ref{prop:extremal}, $\mathcal Z_{pq}$ consists of the
two sets of monomial bases for $p,q$, with arbitrary phases.
The set for $q$ is separated from $V_0$; the squared distance to
the set for $p$ is at least the squared off-monomial mass
$2\sin^2\theta$. Thus no exponent larger than $1/2$ in the
unsquared distance can hold in a uniform estimate of this kind,
even for these fixed spectra.

\section{Fredholm determinants on a unitary orbit}\label{sec:fredholm}

The linear term of $\det(I+zAUBU^*)$ at $z=0$ is
$\tr(AUBU^*)$. For compact normal operators in conjugate Schatten classes,
Dirr and vom Ende \cite[Theorem~2.13(iii)]{dirr} describe the closed
convex hull of these traces by pairing eigenvalues. We give a
multiplicative counterpart under the generalized-circle hypothesis.
For trace-class $A$ we allow an arbitrary bounded normal $B$, which
need not be compact and may have continuous spectrum.

Let $\mathcal H$ be a separable infinite-dimensional complex Hilbert
space. For $1\le p<\infty$, denote by $\mathcal S_p$ the Schatten
$p$-class, and use $\mathcal S_\infty=\mathcal B(\mathcal H)$
with the operator norm. We use the standard trace-ideal inequalities
and trace-norm continuity of the Fredholm determinant from \cite{simon}.
Let $A$ be compact and normal, with nonzero eigenvalues
$(a_j)_{j\in J}$ repeated according to multiplicity. Let $B$ be bounded
and normal. Call $(b_j)_{j\in J}$ \emph{admissible} if $b_j\in\sigma(B)$
and each isolated eigenvalue of finite multiplicity is used at most
that many times. This convention reflects a simple fact. For a normal
operator, every neighborhood of any other spectral point has an
infinite-dimensional spectral subspace.

\begin{theorem}[Fredholm determinant formula]\label{th:fredholm}
Let $1\le p<\infty$ and $1/p+1/q=1$. Assume $A\in\mathcal S_p$,
and $B\in\mathcal S_q$ if $q<\infty$. Set
\[
 \mathcal P=\left\{\prod_{j\in J}(1+a_jb_j):(b_j)_{j\in J}
                                     \text{ admissible}\right\}.
\]
If either spectrum is contained in a generalized circle, then
\[
 \overline{\conv}\{\det(I+AUBU^*):U\text{ unitary on }\mathcal H\}
 =\conv\mathcal P .
\]
Here $\det$ is the Fredholm determinant, and an empty product is
understood to be $1$. The set $\mathcal P$ is compact, and each of its members lies in the closure of the
determinantal range itself.
\end{theorem}

\begin{remark}\label{rem:fredholm}
\textup{(a)} Since $\mathcal H$ is infinite-dimensional and $A$ is compact,
$0\in\sigma(A)$. Thus the hypothesis that $\sigma(A)$ lies on a generalized
circle forces this circle to pass through the origin, as it does for a
self-adjoint $A$; the same applies to $B$ when $q<\infty$. The hypothesis
concerns the whole spectrum and not only the nonzero eigenvalues, because
the reduction to finite dimensions in the proof adds zero eigenvalues.

\textup{(b)} For every admissible sequence,
$\sum_{j\in J}|a_jb_j|\le\|A\|_p\|B\|_q$, where $\|B\|_\infty$ is the
operator norm; for $q<\infty$ this uses the multiplicity restriction.
Hence the products in $\mathcal P$ converge absolutely.

\textup{(c)} The proof shows that $\mathcal P$ is compact. Hence
$\conv\mathcal P$ is compact as well.
\end{remark}
\begin{proof}[Proof of Theorem~\ref{th:fredholm}]
First suppose that $A,B$ are finite-dimensional normal matrices
and that $A$ is invertible. The identity
\[
 \det(I+AUBU^*)=\det A\,\det(A^{-1}+UBU^*)
\]
and Theorem~\ref{th:main} give the desired inclusion in the hull
of the bijective pairing products. If the circle condition is on
$A$, inversion takes its spectrum into a generalized circle;
if it is on $B$, no condition on the geometry of $A^{-1}$ is needed.
Each pairing product occurs by matching eigenbases. For singular
$A$, approximate its zero eigenvalues by nonzero values, on the
same generalized circle when that condition is imposed on $A$.
Continuity of the determinant and of the finitely many pairing
products gives the assertion.

The case $A=0$ is immediate. Suppose first that $A$ has finite rank $r>0$. Fix $U$ and write $C=U^*AU$.
For $\varepsilon>0$ choose a finite Borel partition of $\sigma(B)$
and a spectral point $\beta_\ell$ within $\varepsilon$ of every point
in the $\ell$th cell. We may arrange that whenever $\beta_\ell$ is an isolated eigenvalue of
finite multiplicity, its cell is the singleton $\{\beta_\ell\}$. Indeed, let
$\Sigma_0$ be the set of these eigenvalues. The singletons $\{\beta\}$ with
$\beta\in\Sigma_0$ are open in $\sigma(B)$, and together with the open balls of
radius $\varepsilon$ about the points of $\sigma(B)\setminus\Sigma_0$ they cover
the compact set $\sigma(B)$. Take a finite subcover, list its singletons first,
and replace each ball by the part of $\sigma(B)$ that lies in it and in none of
the sets listed before it. The resulting cells are disjoint Borel sets. Every
point of a ball cell is within $\varepsilon$ of the center $\beta_\ell$ of its
ball; this center lies in $\sigma(B)\setminus\Sigma_0$, although it need not lie
in its cell. If $E_\ell$ are the corresponding
spectral projections, then $B_\varepsilon=\sum_\ell\beta_\ell E_\ell$
converges to $B$ in norm. The finite-dimensional space
\[
                 \mathcal F=\sum_\ell E_\ell\operatorname{ran} C
\]
contains $\operatorname{ran} C$ because $\sum_\ell E_\ell=I$.
It reduces $B_\varepsilon$ by construction; it also reduces $C$,
since $C$ is normal and vanishes on $(\operatorname{ran} C)^\perp$.
Both restrictions to $\mathcal F$ are normal. The extra eigenvalues
of $C|_{\mathcal F}$ are zeros, already in $\sigma(A)$, and the
eigenvalues of $B_\varepsilon|_{\mathcal F}$ belong to $\sigma(B)$.
Thus the circle hypothesis is preserved. The finite result on
$\mathcal F$ puts
$\det(I+CB_\varepsilon)$ in the indicated convex hull, with admissible
choices of the $r$ factors: the value of a singleton cell occurs at most as
often as its multiplicity, and the centers of the balls may be used arbitrarily
often. Since
$\|C(B_\varepsilon-B)\|_1\le\varepsilon\|C\|_1$, trace-norm continuity
of the determinant gives the upper inclusion. The hull is closed
because the admissible tuples form a compact set, each forbidden
overuse of an isolated point being relatively open.

Conversely, given $r$ admissible choices, take disjoint small neighborhoods
of their distinct values. From the respective spectral subspaces we can
choose orthonormal vectors $f_1,\ldots,f_r$ such that
$\|(B-b_jI)f_j\|<\varepsilon$. Choose $U$ to send these vectors to
orthonormal eigenvectors of $A$ for $a_1,\ldots,a_r$. In this basis
the compression of $B$ to their original span tends to
$\diag(b_1,\ldots,b_r)$ as $\varepsilon\to0$. Computing
$\det(I+U^*AUB)$ on that span gives the required limit.

For infinite rank let $A_N$ retain just the first $N$ eigenvalues
of $A$ and put $\delta_N=\|A-A_N\|_p$. By H\"older's inequality,
\[
 \|(A-A_N)UBU^*\|_1\le\delta_N\|B\|_q,\qquad
 \sum_{j>N}|a_jb_j|\le\delta_N\|B\|_q,
\]
where $\|B\|_\infty$ is the operator norm. For $q<\infty$ the
second bound uses compactness of $B$ and the multiplicity constraint.

Let $M_0=\|A\|_p\|B\|_q$. The standard trace-norm continuity
bound for the Fredholm determinant \cite[Chapter~3]{simon}
and telescoping the scalar products give respectively
\[
 \begin{split}
 |\det(I+AUBU^*)-\det(I+A_NUBU^*)|
    &\le e^{1+2M_0}\delta_N\|B\|_q,\\
 \left|\prod_{j\in J}(1+a_jb_j)-\prod_{j\le N}(1+a_jb_j)\right|
    &\le e^{M_0}\delta_N\|B\|_q .
 \end{split}
\]
For the second inequality, in each telescoping term the
product of moduli of the other factors is bounded by
$\exp(\sum_j|a_jb_j|)\le e^{M_0}$.
Every admissible prefix extends to a full admissible sequence by
repeating a spectral point whose every neighborhood has
infinite-dimensional spectral subspace. Such a point exists: otherwise all points of
$\sigma(B)$ would be isolated eigenvalues of finite multiplicity;
the compact spectrum would be finite and $\mathcal H$ finite-dimensional.
The set of admissible sequences is compact in the product topology:
for each isolated eigenvalue of finite multiplicity, using it
too many times is an open condition on a finite set of coordinates.
The uniform product estimate makes the infinite product a continuous
function on this compact space, so $\mathcal P$ is compact.

Let $\mathcal P_N$ be the set of admissible $N$-factor products, and
write $\varepsilon_N=e^{M_0}\delta_N\|B\|_q$. Truncation and extension
of admissible sequences show that the Hausdorff distance between
$\mathcal P_N$ and $\mathcal P$ is at most $\varepsilon_N$, as is the
distance between their convex hulls. By the finite-rank case,
$\det(I+A_NUBU^*)\in\conv\mathcal P_N$. The first uniform estimate
therefore gives $\det(I+AUBU^*)\in\conv\mathcal P$ on passing to the
limit. Conversely, for any product in $\mathcal P$ choose, for
each $N$, a unitary $U_N$ for which the determinant with $A_N$
is within $1/N$ of the corresponding $N$-factor product. The
two uniform estimates show that $\det(I+AU_NBU_N^*)$ converges
to the given product. This gives the reverse inclusion after
taking the closed convex hull.
\end{proof}

\begin{cor}\label{cor:fred-rate}
Under the hypotheses of Theorem~\ref{th:fredholm}, let $A_N$ retain
$N$ nonzero eigenvalues of $A$, where $N\le\rank A$. Then the Hausdorff distance
between $\conv\mathcal P$ and the convex hull of the admissible
$N$-factor products is at most
\[
            \exp(\|A\|_p\|B\|_q)\,\|A-A_N\|_p\|B\|_q .
\]
\end{cor}
\begin{proof}
Pair each product with its prefix, and each admissible prefix
with an extension as in the proof of Theorem~\ref{th:fredholm}.
The scalar product estimate applies in both directions.
The same bound holds for the respective convex hulls by taking
convex combinations of paired points.
\end{proof}

For example, let $B$ be multiplication by a bounded measurable
complex function on $L^2[0,1]$, and let $A$ be self-adjoint and trace
class. The $b_j$ may be
chosen independently from the essential range of the function. Even
the closure on the left is necessary in general. If $B$ is multiplication
by $x$ and $A$ is a rank-one orthogonal projection, the possible
determinants are $1+\int_0^1 x|f(x)|^2\,dx$ with $\|f\|_2=1$.
Neither endpoint of $[1,2]$ is attained.

\begin{cor}\label{cor:pert}
Let $N$ be bounded and normal, $A$ self-adjoint and trace class,
and $z\notin\sigma(N)$. If the products
\[
                   \prod_{j\in J}\left(1+\frac{a_j}{\nu_j-z}\right)
\]
for all admissible choices from $\sigma(N)$ lie in a common open
half-plane bounded by a line through zero, then
$z\notin\sigma(N+UAU^*)$ for every unitary $U$.
\end{cor}
\begin{proof}
The map $\nu\mapsto(\nu-z)^{-1}$ preserves the multiplicity
restrictions. Apply Theorem~\ref{th:fredholm} to $A$ and $(N-zI)^{-1}$.
The convex hull of the displayed products omits zero. Thus the
Fredholm determinant of $I+UAU^*(N-zI)^{-1}$ is nonzero. Multiplying
this invertible operator on the right by $N-zI$ proves the result.
\end{proof}

\section{Further questions}\label{sec:questions}

The example in Remark~\ref{rem:hyp} shows that the first
stationarity relation itself does not extend to arbitrary
normal summands. A possible approach to the general conjecture
would be to find a different family of support-preserving
variations for normal orbits, perhaps associated with real
algebraic curves other than generalized circles.

Theorem~\ref{th:rigid} treats local maxima without requiring
distinct eigenvalues. Proposition~\ref{prop:drift} gives a
related conclusion at all nonsingular stationary points when
the imaginary parts of the second spectrum have one sign.
For mixed signs, it is not clear whether local maximality
can be removed.

The description of extremal bases uses the assumption that
an edge contains only its two endpoint assignments.
It would be useful to characterize the extremal bases when
there are three or more assignments on a common supporting line.
The stability estimate also suggests asking whether convex
inclusion persists under perturbations of the spectrum on the
generalized circle. The estimates proved here assume inclusion
for an open set of the other spectrum; they do not by themselves
establish such a perturbation theorem, in particular when
spectral multiplicities split.
\section*{\normalsize Declaration of competing interest}
The author declares no competing interests.

\section*{\normalsize Declaration of generative AI and AI-assisted technologies in the manuscript preparation process}
ChatGPT (OpenAI) was used to assist with exposition,
literature searches, writing computational scripts,
and developing and reviewing mathematical arguments.
The author has verified all results and takes full
responsibility for the accuracy, originality,
and integrity of the manuscript.

\end{document}